\documentclass[11pt,reqno]{amsart}

\makeatletter
\renewcommand{\subsection}{%
  \@startsection{subsection}{2}{\z@}%
    {.5\linespacing\@plus.7\linespacing}%
    {.35\linespacing}%
    {\normalfont\bfseries}}
\makeatother

\usepackage[T1]{fontenc}
\usepackage{lmodern}
\usepackage{mathtools,amssymb}
\usepackage{microtype}
\usepackage[hidelinks]{hyperref}
\usepackage{enumitem}

\theoremstyle{plain}
\newtheorem{theorem}{Theorem}[section]
\newtheorem{lemma}[theorem]{Lemma}

\newtheorem{corollary}[theorem]{Corollary}
\theoremstyle{definition}
\newtheorem{definition}[theorem]{Definition}
\newtheorem{example}[theorem]{Example}
\theoremstyle{remark}
\newtheorem{remark}[theorem]{Remark}
\numberwithin{equation}{section}

\DeclareMathOperator{\diag}{diag}
\DeclareMathOperator{\rank}{rank}
\newcommand{\mathds}[1]{\mathbb{#1}}
\hypersetup{
  pdftitle={Equivalence Theory for Smith Normal Forms of a Class of Bivariate Polynomial Matrices},
  pdfauthor={Dong Lu and Shuangshuang Tan},
  pdfkeywords={Bivariate polynomial matrices, Smith normal forms, Matrix equivalence}
}

\title[Smith normal forms of bivariate polynomial matrices]{Equivalence Theory for Smith Normal Forms of a Class of Bivariate Polynomial Matrices}

\author{Dong Lu}
\address{School of Mathematics, Southwest Jiaotong University, Chengdu 610031, China}
\email{donglu@swjtu.edu.cn}

\author{Shuangshuang Tan}
\address{School of Mathematics, Southwest Jiaotong University, Chengdu 610031, China}
\email{tss@my.swjtu.edu.cn}

\date{}
\thanks{Dong Lu is the corresponding author.}

\begin{document}

\begin{abstract}
The Smith normal form of a matrix plays a crucial role in linear and multilinear algebra, and has become an important research subject. In this paper, we mainly focus on the equivalence problem between a specific class of bivariate polynomial matrices and their Smith normal forms. By leveraging tools in matrix theory and polynomial ideal theory, we prove that the necessary and sufficient condition for this class of bivariate polynomial matrices to be equivalent to their Smith normal forms is that, for each order $i$, the $i\times i$ reduced minors generate the unit ideal. Compared with the existing theories on the equivalence of bivariate polynomial matrices, this result enables determining whether the relevant class of bivariate matrices is equivalent to their Smith normal forms within a broader scope. We demonstrate the validity of this equivalence theory by means of an illustrative example.
\end{abstract}

\maketitle

\section{Introduction}\label{sec:intro}

 The equivalence problem between polynomial matrices and their Smith normal forms has been studied over the past several decades due to its wide-ranging applications in fields such as linear algebra, multidimensional systems, and combinatorial mathematics (see~\cite{Kailath1980Linear,Bose1995Multi,Bessenrodt2015Smith} and references therein). For the univariate case, a polynomial matrix is always equivalent to its Smith normal form. This is because the univariate polynomial ring is a principal ideal domain, and univariate polynomial matrices can be reduced to their Smith normal forms using the Euclidean algorithm. However, for the case where the number of variables is at least two, whether a matrix is equivalent to its Smith normal form remains an open problem~\cite{Frost1981Equ,Cluzeau2015A}.

 In recent years, certain equivalence theories and algorithms for some classes of multivariate polynomial matrices have been developed (see, e.g.,~\cite{Pugh2005Equ,Boudellioua2010Serre,Li2017OnT,Zheng2024Bivariate}) using completely different approaches from those of the univariate case. For instance, by reducing modulo univariate irreducible polynomials, Li et al.~\cite{LiD2019Some} constructed a homomorphic mapping from the bivariate polynomial ring to a principal ideal domain, and solved the equivalence problem between bivariate polynomial matrices (with determinants being univariate irreducible polynomials) and their Smith normal forms. By utilizing the localization technique in commutative algebra, Guan et al.~\cite{Guan2025New} extended this result to the multivariate case, resolving the corresponding equivalence problem. Owing to the lack of a well-developed theory for multivariate polynomial rings, the equivalence problem between multivariate polynomial matrices and their Smith normal forms is far from being solved. Therefore, this paper considers the equivalence problem between a new specific class of bivariate polynomial matrices and their Smith normal forms, aiming to propose a new theory to advance the development of this research direction.

 In 1978, Frost and Storey~\cite{Frost1978Equ} asserted a necessary and sufficient condition for any bivariate polynomial matrix to be equivalent to its Smith normal form: the reduced minors of each order of the matrix generate the unit ideal. For a full-rank matrix $F\in K[x,y]^{l\times l}$, Li et al.~\cite{Li2022Li} refuted this claim via a counterexample where $\det(F) = (y-f_1(x))(y-f_2(x))$ for distinct $f_1,f_2\in K[x]$. Subsequently, Lu et al.~\cite{Lu2025Smith} provided a further counterexample, demonstrating the assertion does not necessarily hold when the $y$-degree of $\det(F)$ is at least $2$. Against this backdrop, we focus on bivariate polynomial matrices of the following form:
 \[F\in K[x,y]^{l\times m} ~ \text{ satisfies } ~ d_r(F) = f(py-q)^t,\]
 where $r$ denotes the rank of $F$ with $1\leq r\leq \min\{l,m\}$, $d_r(F)$ is the greatest common divisor of all the $r\times r$ minors of $F$, $t$ is a positive integer, $f\in K[x]\setminus \{0\}$ and $p,q\in K[x]$ satisfy $\gcd(p,q) = 1$ and $p \neq 0$. We shall investigate whether the above assertion holds for this class of bivariate polynomial matrices.

 The authors in~\cite{Lu2025Smith,Lu2025-04-Theory} considered the cases where $t=1$ and $p=1$, respectively. Clearly, both are special instances of the class described above. The present paper is a nontrivial generalization of their conclusions, for the following two reasons. First, when $t>1$, the proof technique in~\cite{Lu2025Smith} does not account for the difficulties arising from multiple extractions of $py - q$ from $F$. Second, when $p\in K[x]\setminus K$, the approach in~\cite{Lu2025-04-Theory} fails to address the case where $f$ and $p$ have common zeros.

 The rest of the paper is organized as follows. In Section~\ref{Sec_Preliminaries}, we first introduce some basic concepts, and then present some existing lemmas on matrix equivalence. In Section~\ref{Sec_theory}, we put forward the equivalence theory of this paper, determining when bivariate polynomial matrices of the aforementioned class are equivalent to their Smith normal forms. In Section~\ref{Sec_example}, we illustrate with an example how to reduce bivariate polynomial matrices of this class to their Smith normal forms. In Section~\ref{Sec_conclusion}, we conclude this paper.

\section{Preliminaries}\label{Sec_Preliminaries}

 Let $K$ be a field, let $\overline{K}$ be an algebraic closure of $K$, and let $K[x,y]$ be the bivariate polynomial ring in $x,y$ over $K$. Let $f_1,\ldots,f_l\in K[x,y]$. We use $\langle f_1,\ldots,f_l \rangle$ and $\diag\{f_1,\ldots,f_l\}$ to represent the ideal in $K[x,y]$ generated by $f_1,\ldots,f_l$ and the $l\times l$ diagonal matrix whose diagonal elements are $f_1,\ldots,f_l$, respectively.

 Let $f,g\in K[x,y] \setminus \{0\}$. A greatest common divisor (gcd) of $f$ and $g$ is an element $d\in K[x,y]$ such that: (1) $d$ divides both $f$ and $g$; (2) every common divisor of $f$ and $g$ divides $d$. Recall that $K[x,y]$ is a unique factorization domain (UFD). A standard result in algebra states that the gcd of any two nonzero elements in a UFD exists and is unique up to multiplication by a unit in the ring~\cite{Cox2007}. In $K[x,y]$, the units are precisely the nonzero constants in $K$. To eliminate this ambiguity and fix a unique canonical representative for each gcd equivalence class, we adopt the universal convention throughout this paper that all nonzero gcds are taken to be monic polynomials with respect to a fixed monomial order. This normalization is completely harmless and does not affect any of our subsequent results. We set $\gcd(0,\ldots,0)=0$ and write $f\doteq g$ if $f=ug$ for some $u\in K^\times$.

 Let $p,q\in K[x]$ with $\gcd(p,q) = 1$, where $p\neq 0$. For notational convenience, we define the polynomial $\varphi\in K[x,y]$ by
 \[\varphi(x,y) \triangleq p(x)y-q(x).\]
 Then $\varphi$ is a linear polynomial in $K[x,y]$ with respect to $y$, and it is clearly irreducible over $K[x,y]$. We assume that $\varphi$ is monic with respect to the fixed monomial order.

 Let $K[x,y]^{l\times m}$ be the set of $l\times m$ matrices with entries in $K[x,y]$, where $l,m$ are two positive integers. Let $F\in K[x,y]^{l\times m}$. For $i=1,\ldots,\min\{l,m\}$, we use $I_i(F)$ and $d_i(F)$ to denote the ideal generated by all the $i\times i$ minors of $F$ and the gcd of all the $i\times i$ minors of $F$, respectively. Here, we make the convention that $d_0(F) \equiv 1$. If $l=m$, then $d_l(F) \doteq \det(F)$.

\subsection{Fundamental Concepts}

\begin{definition}\label{def_Smithform}
 Let $F \in K[x, y]^{l \times m}$ with rank $r$, and let $\omega_{i}$ be a polynomial in $K[x,y]$ defined as follows:
 \[ \omega_{i}= \frac{d_{i}(F)}{d_{i-1}(F)}, ~~ i=1,\ldots,r.\]
 Then the Smith normal form of $F$ is given by
 \[\begin{pmatrix}
     \diag\{\omega_1,\ldots, \omega_r\} &  0_{r \times (m-r)}  \\
         0_{(l-r)\times r}    &  0_{(l-r)\times (m-r)}
     \end{pmatrix}.\]
\end{definition}

 In the above definition, $F$ has rank $r$, meaning that there exists at least one nonzero $r\times r$ minor of $F$, and all $(r+1)\times (r+1)$ minors are zero. Li et al.~\cite{Li2025Smith} proved that $\omega_1,\ldots,\omega_r$ satisfy the divisibility property $\omega_{1} \mid \omega_{2} \mid  \cdots  \mid \omega_{r}$. This implies that Definition~\ref{def_Smithform} is a natural generalization of the Smith normal form of the characteristic matrix in linear algebra.

\begin{definition}
 Let $U \in K[x,y]^{l \times l}$. Then $U$ is said to be unimodular if $\det(U)$ is a nonzero constant in $K$.
\end{definition}

 We now introduce the notion of matrix equivalence.

\begin{definition}
 Let $F, Q \in K[x,y]^{l \times m}$. Then $F$ is said to be equivalent to $Q$ if there are two unimodular matrices $U \in K[x,y]^{l \times l}$ and $V\in K[x,y]^{m \times m}$ such that $F = UQV$. For convenience, $F$ being equivalent to $Q$ is denoted by $F \sim Q$.
\end{definition}

\begin{definition}[\cite{Lin1988On}]
 Let $F \in K[x,y]^{l \times m}$ have rank $r\geq 1$. Given an integer $i$ with $1 \leq i \leq r$, let $a_{i1}, \ldots, a_{i\beta}$ be all the $i \times i$ minors of $F$, where $\beta=\binom{l}{i}\binom{m}{i}$. Extracting $d_{i}(F)$ from $a_{i1}, \ldots, a_{i\beta}$ yields
 \[ a_{ij}=d_{i}(F) \cdot b_{ij}, ~ j=1, \ldots, \beta.\]
 Then, $b_{i1}, \ldots, b_{i\beta}$ are called the $i \times i$ reduced minors of $F$. For convenience, we use $J_i(F)$ to denote the ideal in $K[x,y]$ generated by $b_{i1}, \ldots, b_{i\beta}$.
\end{definition}

\begin{definition}[\cite{Cox2007}]
 Let $\mathcal{I}$ be an ideal in $K[x,y]$. Then we call
 \[\mathds{V}(\mathcal{I}) = \left\{ (x_0, y_0)\in \overline{K}^2 \mid h(x_0, y_0) = 0 \text{ for all } h\in \mathcal{I}\right\}\]
 the affine variety defined by $\mathcal{I}$.
\end{definition}

 Li et al. in~\cite{Li2022Li} proved that $\mathds{V}(\mathcal{I}) = \emptyset$ if and only if $\mathcal{I} = K[x,y]$.

\subsection{Quillen--Suslin Theorem and Matrix Factorization Theorems}

 \begin{definition}[\cite{Youla1979Notes}]
  Let $A \in K[x,y]^{l \times m}$ be of full row rank, where $l \leq m$. Then $A$ is said to be zero left prime (ZLP) if $I_l(A) = K[x,y]$. Similarly, $A \in K[x,y]^{m \times l}$ can be defined as a zero right prime (ZRP) matrix.
 \end{definition}

 Let $U\in K[x,y]^{l \times l}$ be unimodular, and let $U_1$ be an $r \times l$ submatrix of $U$ with $1\leq r\leq l$. By the Laplace Expansion Formula~\cite{Strang2010Linear}, it follows immediately that $U_1$ is a ZLP matrix. Moreover, the Smith normal form of $U_1$ is $(\mathbf{I}_r,0_{r\times (l-r)})$, where $\mathbf{I}_r$ is the $r\times r$ identity matrix. The well-known theorem below, referred to as the Quillen--Suslin Theorem~\cite{Quillen1976Projective,Suslin1976Projective}, states that any ZLP matrix is equivalent to its Smith normal form.

\begin{theorem}[Quillen--Suslin Theorem,~\cite{Quillen1976Projective,Suslin1976Projective}]\label{QS_Coro}
 Let $A \in K[x,y]^{l \times m}$ be a ZLP matrix, where $l \leq m$. Then there exists a unimodular matrix $U \in K[x,y]^{m \times m}$ such that $AU = (\mathbf{I}_l,0_{l\times (m-l)})$.
\end{theorem}

 By applying the Quillen--Suslin Theorem, Wang and Feng~\cite{Wang2004} factorized a bivariate polynomial matrix satisfying a special condition into the product of a polynomial matrix and a ZLP matrix.

\begin{lemma}[\cite{Wang2004}]\label{Lin-Bose Con}
 Let $F\in K[x,y]^{l\times m}$ with $\rank(F)=r$ and $J_r(F) = K[x,y]$, where $1 \leq r \leq \min\{l,m\}$. Then there exist $G_1\in K[x,y]^{l\times r}$ and $F_1\in K[x,y]^{r\times m}$ such that $F = G_1F_1$ with $F_1$ being a ZLP matrix.
\end{lemma}

 In their study of the factorization problem of bivariate polynomial matrices, Guiver and Bose~\cite{Guiver1982Poly} proposed the following Primitive Factorization Theorem, which  will play an important role in solving the equivalence problem between bivariate polynomial matrices and their Smith normal forms in this paper.

\begin{theorem}[Primitive Factorization Theorem,~\cite{Guiver1982Poly}]\label{PFT}
 Let $F\in K[x,y]^{l\times m}$ be of full row rank with $l \leq m$, and let $h\in K[x]$ be a divisor of $d_l(F)$. Then there exist $G_1\in K[x,y]^{l\times l}$ and $F_1\in K[x,y]^{l\times m}$ such that $F = G_1F_1$ with $\det(G_1) = h$.
\end{theorem}

\subsection{Existing Equivalence Lemmas}

 By the Cauchy--Binet Formula~\cite{Strang2010Linear}, it is easy to prove that $d_i(F),I_i(F),J_i(F)$ are invariants under matrix equivalence, as follows.

\begin{lemma}\label{lem-invariant}
 Let $F_1\in K[x,y]^{l \times m}$ have rank $r\geq 1$, and let $F_2 \in K[x,y]^{l \times m}$. If $F_1 \sim F_2$, then $d_i(F_1)=d_i(F_2)$, $I_i(F_1)=I_i(F_2)$ and $J_i(F_1)=J_i(F_2)$, where $i=1,\ldots,r$.
\end{lemma}

 If $F_1\sim F_2$, then Lemma~\ref{lem-invariant} gives that the Smith normal form of $F_1$ is the same as that of $F_2$. Let $F\in K[x,y]^{l\times m}$ with $\rank(F) = r$, and let $S_F$ be the Smith normal form of $F$, where $1\leq r \leq \min\{l,m\}$. Clearly, $J_i(S_F) = K[x,y]$ for $i=1,\ldots, r$. If $F\sim S_F$, then $J_i(F) = K[x,y]$ for $i=1,\ldots, r$. It follows that a necessary condition for $F$ to be equivalent to $S_F$ is that all reduced minors of each order of $F$ generate the unit ideal. For the matrices in this paper, we prove that this condition is also sufficient.

\begin{lemma}[\cite{Liu2024The}]\label{Liu24-lem-3}
 Let $F,F_1,F_2\in K[x,y]^{l\times l}$ satisfy $F \sim F_1F_2$. If there exists some integer $k$ with $1 \leq k \leq l$ such that $d_k(F)= d_k(F_1)\neq 0$, then $d_k(F_2) = 1$. Moreover, if $J_k(F) = K[x,y]$, then $J_k(F_1)=J_k(F_2) = K[x,y]$.
\end{lemma}

 When $F_1$ and $F_2$ as defined in Lemma~\ref{Liu24-lem-3} are of full rank and satisfy $\gcd(\det(F_1),\det(F_2))=1$, Lu et al.~\cite{Lu2025Smith} established the following property.

\begin{lemma}[\cite{Lu2025Smith}]\label{Lu24_lemma-On}
 Let $F_1,F_2,F\in K[x,y]^{l\times l}$ be of full rank and satisfy $F=F_1F_2$ and $\gcd(\det(F_1),\det(F_2))=1$. Then $d_i(F) = d_i(F_1)\cdot d_i(F_2)$ for  $i=1,\ldots,l$. Moreover, if $J_i(F) = K[x,y]$, then $J_i(F_1) = J_i(F_2) = K[x,y]$, where $i=1,\ldots,l$.
\end{lemma}

 Based on Lemma~\ref{Lu24_lemma-On} and the localization technique, Lu et al.~\cite{Lu2025Smith} further derived the following important conclusion.

\begin{lemma}[\cite{Lu2025Smith}]\label{lem-Lu25LAA-3}
 Let $F\in K[x,y]^{l\times l}$ be of full rank with $\det(F) = g(x)\cdot y + f(x)$, where $g,f\in K[x]$. Then $F$ is equivalent to its Smith normal form if and only if $J_i(F) = K[x,y]$ for $i=1,\ldots,l$.
\end{lemma}

 It is noteworthy that $g$ can be zero in the above lemma, in which case $\det(F) = f \in K[x]\setminus\{0\}$; this scenario will be frequently employed in subsequent proofs.

\begin{lemma}\label{lem-Lu25-04-1}
 Let
 \[A = \diag\{h_1,\ldots,h_l\} \cdot U \cdot \diag\{\varphi^{t_1},\ldots,\varphi^{t_l}\},\]
 where the monic polynomials $h_1,\ldots,h_l\in K[x,y] \setminus \{0\}$ satisfy $h_1\mid \cdots \mid h_l$ and $\gcd(h_l,\varphi)=1$, $U\in K[x]^{l\times l}$ is a unimodular matrix, and $t_1,\ldots,t_l$ are integers with $0 \leq t_1\leq \cdots \leq t_l$. Then the Smith normal form of $A$ is
 \[S_A = \diag\{h_1\varphi^{t_1},\ldots,h_l\varphi^{t_l}\}.\]
\end{lemma}

\begin{proof}
 Since $\gcd(h_l,\varphi)=1$, it follows from Lemmas~\ref{lem-invariant} and~\ref{Lu24_lemma-On} that the Smith normal form of $A$ is $S_A$.
\end{proof}

\begin{lemma}\label{lemma-Lu2025-01}
 Let
 \[ A = \diag\{h_1,\ldots,h_k,\underbrace{h,\ldots,h}_{l-k}\} \cdot \begin{pmatrix} \mathbf{I}_k &  \\  & B \end{pmatrix},\]
 where the monic polynomials $h_1,\ldots,h_k,h\in K[x,y] \setminus \{0\}$ satisfy $h_1\mid \cdots \mid h_k\mid h$, $k$ is an integer with $0 \leq k \leq l-1$, and $B\in K[x,y]^{(l-k)\times (l-k)}$ is of full rank. Then
 \[d_i(B) = \frac{d_{k+i}(A)}{h_1\cdots h_kh^{i}} ~ \text{ and } ~
   J_i(B) = J_{k+i}(A),\]
 where $i=1,\ldots,l-k$.
\end{lemma}

\begin{remark}
 Lemma~\ref{lemma-Lu2025-01} and Lemma~3.6 in~\cite{Lu2025-04-Theory} differ slightly in their conclusions. Although their proofs are largely the same, for the sake of the rigor of the argument and the ease of understanding, we present the complete proof of Lemma~\ref{lemma-Lu2025-01} here.
\end{remark}

\begin{proof}
 For any two given strictly increasing index sets $\{s_1,\ldots,s_{i}\}$ (with $1 \leq s_1 < \cdots <s_i \leq l-k$) and $\{j_1,\ldots,j_{i}\}$ (with $1 \leq j_1 < \cdots <j_i \leq l-k$), the following determinant
 \begin{align}\label{reduced-eq1}
 \det\left(A\begin{pmatrix}\begin{smallmatrix}
 1 & \cdots & k & (k+s_1) & \cdots & (k+s_{i}) \\
 1 & \cdots & k & (k+j_1) & \cdots & (k+j_{i})\end{smallmatrix}\end{pmatrix}\right) = h_1\cdots h_kh^{i} \det\left(B\begin{pmatrix}\begin{smallmatrix}s_1 & \cdots & s_{i} \\ j_1 & \cdots & j_{i}\end{smallmatrix}\end{pmatrix}\right)
 \end{align}
 is a $(k+i)\times (k+i)$ minor of $A$. Let $\alpha_1,\ldots,\alpha_N\in K[x,y]$ be all the $i\times i$ minors of $B$, where $N = \binom{l-k}{i}^2$. It follows from Equation~\eqref{reduced-eq1} that the following set
 \begin{align}\label{reduced-eq1-2}
  \{h_1\cdots h_kh^{i}\alpha_1,\ldots, h_1\cdots h_kh^{i}\alpha_N\}
 \end{align}
 is a part of the set formed by all the $(k+i)\times (k+i)$ minors of $A$. Obviously,
 \begin{equation*}\label{reduced-eq2}
  \gcd(h_1\cdots h_kh^{i}\alpha_1,\ldots, h_1\cdots h_kh^{i}\alpha_N) = h_1\cdots h_kh^{i}\cdot d_{i}(B).
 \end{equation*}
 Let $\beta_1,\ldots,\beta_\eta\in K[x,y]$ be all the $(k+i)\times (k+i)$ minors of $A$ other than those indexed as in \eqref{reduced-eq1-2}, where $\eta = \binom{l}{k+i}^2 - N$. If $k=0$ or $i=l-k$, then $\eta=0$ and~\eqref{reduced-eq1-2} suffices. Otherwise, we may assume that
 \[\beta_1 = \det\left(A\begin{pmatrix}\begin{smallmatrix}
 1 & \cdots & k-1 & k+1 & \cdots & k+i+1 \\
 1 & \cdots & k-1 & k+1 & \cdots & k+i+1\end{smallmatrix}\end{pmatrix}\right).\]
 Then
 \begin{align}\label{reduced-eq3}
  \beta_1 = h_1\cdots h_{k-1} h^{i+1} \det\left(B\begin{pmatrix}\begin{smallmatrix}1 & \cdots & i+1 \\ 1 & \cdots & i+1\end{smallmatrix}\end{pmatrix}\right).
 \end{align}
 Since $\det\left(B\begin{pmatrix}\begin{smallmatrix}1 & \cdots & i+1 \\ 1 & \cdots & i+1\end{smallmatrix}\end{pmatrix}\right)$ is an $(i+1)\times (i+1)$ minor of $B$, the Laplace Expansion Formula gives
 \[d_{i}(B) \mid \det\left(B\begin{pmatrix}\begin{smallmatrix}1 & \cdots & i+1 \\ 1 & \cdots & i+1\end{smallmatrix}\end{pmatrix}\right).\]
 This implies that
 \begin{equation*}\label{reduced-eq4}
  h_1\cdots h_kh^{i}\cdot d_{i}(B) \mid \beta_1.
 \end{equation*}
 Each nonzero $\beta_j$ omits the same indices $T$ among the first $k$ rows and columns, so $\beta_j=h_1\cdots h_kh^i(\prod_{a\in T}h/h_a)\delta$ for some minor $\delta$ of $B$ of order $i+|T|$. By the same method, we can deduce that
 \begin{equation*}\label{reduced-eq5}
  h_1\cdots h_kh^{i}\cdot d_{i}(B) \mid \beta_j, \text{ where } j = 1,\ldots, \eta.
 \end{equation*}
 Hence, it follows that
 \begin{equation*}\label{reduced-eq6}
 \begin{split}
  d_{k+i}(A) &= \gcd\left(h_1\cdots h_kh^{i}\alpha_1,\ldots, h_1\cdots h_kh^{i}\alpha_N,\beta_1,\ldots,\beta_\eta\right)  \\
   &= \gcd\left(\gcd(h_1\cdots h_kh^{i}\alpha_1,\ldots, h_1\cdots h_kh^{i}\alpha_N),\beta_1,\ldots,\beta_\eta\right) \\
   &= \gcd\left(h_1\cdots h_kh^{i}\cdot d_{i}(B),\beta_1,\ldots,\beta_\eta\right)\\
   &= h_1\cdots h_kh^{i}\cdot d_{i}(B).
 \end{split}
 \end{equation*}
 Moreover,
 \begin{align}\label{reduced-eq7}
  J_{k+i}(A) = \langle \frac{\alpha_1}{d_i(B)},\ldots, \frac{\alpha_N}{d_i(B)}, \frac{\beta_1}{h_1\cdots h_kh^{i}\cdot d_i(B)},\ldots,\frac{\beta_\eta}{h_1\cdots h_kh^{i}\cdot d_i(B)} \rangle,
 \end{align}
 where $J_i(B) = \langle \frac{\alpha_1}{d_i(B)},\ldots, \frac{\alpha_N}{d_i(B)} \rangle$. Since $\det\left(B\begin{pmatrix}\begin{smallmatrix}1 & \cdots & i+1 \\ 1 & \cdots & i+1\end{smallmatrix}\end{pmatrix}\right)$ can be expressed as a linear combination of $\alpha_1,\ldots, \alpha_N$ over $K[x,y]$, there exist $g_1,\ldots,g_N\in K[x,y]$ such that
 \[\det\left(B\begin{pmatrix}\begin{smallmatrix}1 & \cdots & i+1 \\ 1 & \cdots & i+1\end{smallmatrix}\end{pmatrix}\right) = g_1\alpha_1 + \cdots + g_N\alpha_N.\]
 This implies that
 \[\frac{1}{d_i(B)}\cdot \det\left(B\begin{pmatrix}\begin{smallmatrix}1 & \cdots & i+1 \\ 1 & \cdots & i+1\end{smallmatrix}\end{pmatrix}\right) \in J_i(B).\]
 It follows from Equation~\eqref{reduced-eq3} that
 \begin{equation*}\label{reduced-eq8}
  \frac{\beta_1}{h_1\cdots h_kh^{i}\cdot d_i(B)} = \frac{h}{h_k} \cdot \frac{1}{d_i(B)} \cdot \det\left(B\begin{pmatrix}\begin{smallmatrix}1 & \cdots & i+1 \\ 1 & \cdots & i+1\end{smallmatrix}\end{pmatrix}\right) \in J_i(B).
 \end{equation*}
 Adopting the same reasoning, we can conclude that
 \begin{align}\label{reduced-eq10}
  \frac{\beta_j}{h_1\cdots h_kh^{i}\cdot d_i(B)} \in J_i(B) ~\text{ for }~ j=1,\ldots,\eta.
 \end{align}
 Combining Equations~\eqref{reduced-eq7} and~\eqref{reduced-eq10}, we get
 \begin{equation*}\label{reduced-eq11}
 J_{k+i}(A) = J_{i}(B)  ~\text{ for }~ i=1,\ldots,l-k.
 \end{equation*}
\end{proof}

\section{Equivalence Theory}\label{Sec_theory}

 For the problem addressed in this paper, our approach is to first consider the case where $F$ is a square matrix of full rank, and then extend it to the general case by applying the Quillen--Suslin Theorem.

 Let $F\in K[x,y]^{l\times l}$ with $\det(F) = f\varphi^t$, where $f\in K[x]\setminus \{0\}$ and $t$ is a positive integer. We already know that ``$J_i(F) = K[x,y]$ for $i=1,\ldots,l$'' is a necessary condition for $F$ to be equivalent to its Smith normal form. Thus, we next prove that it is a sufficient condition via the following strategy:
 \begin{enumerate}
   \item Factorize $F$ by the Primitive Factorization Theorem, yielding the equivalence relation: $F\sim \diag\{f_1,\ldots,f_l\} \cdot F_1$, where $f_1,\ldots,f_l\in K[x]$ satisfy $f_1\mid \cdots \mid f_l$ and $f = f_1\cdots f_l$;

   \item Extract $\varphi$ from $F_1$, where $r_1=\rank(F_1(x,q/p))$, such that there exists a unimodular matrix $U_1\in K[x]^{l\times l}$ satisfying $F_1 = U_1\cdot \diag\{1,\ldots,1,\underbrace{\varphi,\ldots,\varphi}_{l-r_1}\}\cdot F_2$;

   \item Prove that $\diag\{f_1,\ldots,f_{r_1}, f_{r_1+1},\ldots,f_l\} \cdot U_1\cdot \diag\{1,\ldots,1,\underbrace{\varphi,\ldots,\varphi}_{l-r_1}\}$ is equivalent to its Smith normal form;

   \item Absorb the right unimodular factor into $F_2$. If $F_2$ is not unimodular, set $r_2=\rank(F_2(x,q/p))$, extract $\varphi$ from $F_2$ and prove that \[\diag\{f_1,\ldots,f_{r_1},f_{r_1+1}\varphi,\ldots,f_l\varphi\} \cdot U_2\cdot \diag\{1,\ldots,1,\underbrace{\varphi,\ldots,\varphi}_{l-r_2}\}\]
        is equivalent to its Smith normal form, where $U_2\in K[x]^{l\times l}$ is unimodular and $r_2 \geq r_1$;

   \item Repeat the above process until $F$ is reduced to its equivalent Smith normal form.
 \end{enumerate}
 At this point, we address the obstacles in the strategy sequentially so as to ultimately achieve our goal.

 We consider the following mapping:
 \[\begin{array}{cccc}
    \psi_{pq}:  & K[x,y] &  \longrightarrow & K(x) \\
           & h(x,y) &  \longmapsto & h(x,\frac{q}{p}), \\
 \end{array}\]
 where $K(x)$ is the rational fraction field of $K[x]$. Obviously, $\psi_{pq}(\varphi(x,y)) = \varphi(x,\frac{q}{p}) = 0$. It is easy to verify that $\psi_{pq}$ is a homomorphism from $K[x,y]$ to $K(x)$. This homomorphism can extend canonically to the homomorphism $\psi_{pq}: K[x,y]^{l\times l} \rightarrow K(x)^{l\times l}$ by applying $\psi_{pq}$ entry-wise.

\begin{lemma}[\cite{Lu2025Smith}]\label{lem-Lu25LAA}
 Let $h\in K[x,y]\setminus \{0\}$. Then $\varphi \mid h$ if and only if $h(x,\frac{q}{p}) = 0$.
\end{lemma}

 \begin{lemma}\label{lemma-Lu25Theory-1}
  Let $F\in K[x,y]^{l\times l}$. If $\rank(\psi_{pq}(F)) = r$, then there is a unimodular matrix $V\in K[x]^{l\times l}$ such that
  \[F = V \cdot \diag\{1,\ldots,1,\underbrace{\varphi,\ldots,\varphi}_{l-r} \}\cdot F_1,\]
  where $r$ is an integer with $0 \leq r \leq l-1$, and $F_1\in K[x,y]^{l\times l}$.
 \end{lemma}

 \begin{proof}
  Let $s$ be a sufficiently large positive integer such that
  \[p^s \cdot \psi_{pq}(F) \in K[x]^{l\times l}.\]
  It follows from $\rank(\psi_{pq}(F)) = r$ that $\rank(p^s \cdot \psi_{pq}(F)) = r$. Since $K[x]$ is a Euclidean domain, there is a unimodular matrix $U\in K[x]^{l\times l}$ such that
  \begin{equation*}\label{equ-lemma-1}
   U \cdot (p^s \cdot \psi_{pq}(F)) = \begin{pmatrix} F' \\ 0_{(l-r)\times l} \end{pmatrix},
  \end{equation*}
  where $F'\in K[x]^{r\times l}$. Let $A = U F$. Since $\psi_{pq}$ is a homomorphism from $K[x,y]^{l\times l}$ to $K(x)^{l\times l}$, we obtain
  \begin{equation}\label{equ-lemma-2}
   p^s \cdot \psi_{pq}(A) = U \cdot (p^s \cdot \psi_{pq}(F)) = \begin{pmatrix} F' \\ 0_{(l-r)\times l} \end{pmatrix}.
  \end{equation}
  Equation~\eqref{equ-lemma-2} implies that the last $l-r$ rows of $\psi_{pq}(A)$ are zero vectors. Based on Lemma~\ref{lem-Lu25LAA}, all entries in the last $l-r$ rows of $A$ are divisible by $\varphi$. This shows that there exists $F_1\in K[x,y]^{l\times l}$ such that
  \begin{equation}\label{equ-lemma-3}
   A = \diag\{1,\ldots,1,\underbrace{\varphi,\ldots,\varphi}_{l-r} \}\cdot F_1.
  \end{equation}
  Let $V = U^{-1}$. Then by Equation~\eqref{equ-lemma-3} we have
  \begin{equation*}\label{equ-lemma-4}
   F = V \cdot \diag\{1,\ldots,1,\varphi,\ldots,\varphi\}\cdot F_1.
  \end{equation*}
 \end{proof}

 \begin{lemma}\label{lemma-Lu25Theory-2}
  Let $G \in K[x,y]^{l \times l}$, and let $r$ be an integer with $0 \leq r \leq l-1$. If there exist two strictly increasing index sets $\{i_1,\ldots,i_r\}$ and $\{j_1,\ldots,j_r\}$ of $\{1,\ldots,l\}$ such that $\varphi \nmid \det\Bigl(G\begin{pmatrix}\begin{smallmatrix}i_1~\cdots ~i_r \\ j_1~\cdots ~j_r \end{smallmatrix}\end{pmatrix}\Bigr)$, and for any integer $i_{r+1}\in \{1,\ldots,l\} \setminus \{i_1,\ldots,i_r\}$ and any strictly increasing index set $\{k_1,\ldots,k_{r+1}\}$ of $\{1,\ldots,l\}$ we have $\varphi \mid \det\Bigl(G\begin{pmatrix}
  \begin{smallmatrix}i_1~\cdots ~i_r~ i_{r+1}\\ k_1~\cdots~ k_r  ~ k_{r+1}\end{smallmatrix} \end{pmatrix}\Bigr)$, then $\rank(\psi_{pq}(G)) = r$.
 \end{lemma}

 When $r=0$, we adopt the convention that the empty minor is $1$. In this case, every entry of $G$ is divisible by $\varphi$, so $\psi_{pq}(G)=0$. For $r\geq 1$, the proof is essentially the same as that of Lemma~3.6 in~\cite{Zheng2023New} and is therefore omitted.

 \begin{lemma}\label{lemma-Lu25Theory-3}
  Let $F\in K[x,y]^{l\times l}$ be of full rank, and let $S_F = \diag\{f_1\varphi^{t_1}, \ldots,f_l \varphi^{t_l}\}$ be the Smith normal form of $F$, where $f_1,\ldots,f_l\in K[x]$ satisfy $f_1\mid \cdots \mid f_l$, and $t_1,\ldots,t_l$ are integers with $0 \leq t_1 \leq \cdots \leq t_l$. If there are two integers $r$ (with $0 \leq r \leq l-1$) and $t'$ (with $t_r \leq t' < t_{r+1}$, where $t_0=0$) such that
  \[ F\sim \diag\{f_1\varphi^{t_1}, \ldots,f_r\varphi^{t_r},f_{r+1}\varphi^{t'}, \ldots,f_l\varphi^{t'}\} \cdot G\]
  for some matrix $G\in K[x,y]^{l\times l}$, then $\rank(\psi_{pq}(G)) = r$.
 \end{lemma}

 \begin{proof}
  Let $\Lambda = \diag\{f_1\varphi^{t_1},\ldots,f_r\varphi^{t_r},
  f_{r+1}\varphi^{t'}, \ldots,f_l\varphi^{t'}\}$ and $A = \Lambda G$. If $r=0$, then $\varphi^{t_1}\mid d_1(A)$ and $t_1>t'$ imply $\varphi\mid d_1(G)$, as $\varphi\nmid f_i$ for all $i$. Hence assume $r>0$. Clearly, $d_r(\Lambda) = f_1\cdots f_r \varphi^{t_1+\cdots+t_r}$. Since $F\sim A$, we get $d_i(F) = d_i(A)$ for $i=1,\ldots,l$. This shows that $d_r(A) = d_r(\Lambda)$. It follows from Lemma~\ref{Liu24-lem-3} that $d_r(G) = 1$. Hence, we derive that there exists at least one $r\times r$ minor $g$ of $G$ such that $\varphi \nmid g$. Lemma~\ref{lem-Lu25LAA} guarantees that $\psi_{pq}(g) \neq 0$. This yields that $\rank(\psi_{pq}(G)) \geq r$. In the following, we prove $\rank(\psi_{pq}(G)) = r$.

  We consider the case of $t_r < t'$. We assert that the first $r$ rows of $\psi_{pq}(G)$ are linearly independent over $K(x)$. Suppose that the assertion does not hold; then for any subset $\{j_1,\ldots,j_r\}$ of $\{1,\ldots,l\}$ with $1 \leq j_1 < \cdots < j_r \leq l$, we have
  \[ \varphi \mid \det\left(G\begin{pmatrix}\begin{smallmatrix}1~\cdots ~r\\ j_1~\cdots~ j_r\end{smallmatrix}\end{pmatrix}\right).\]
  Let $\tau = \sum_{i=1}^{r}t_i$. Since $A = \Lambda G$, we have
  \[\det\left(A\begin{pmatrix}\begin{smallmatrix}1~\cdots ~r\\ j_1~\cdots~ j_r\end{smallmatrix}\end{pmatrix}\right) = f_1\cdots f_r \varphi^{\tau} \cdot \det\left(G\begin{pmatrix}\begin{smallmatrix}1~\cdots ~r\\ j_1~\cdots~ j_r\end{smallmatrix}\end{pmatrix}\right).\]
  Thus,
  \[\varphi^{\tau+1} \mid \det\left(A\begin{pmatrix}\begin{smallmatrix}1~\cdots ~r\\ j_1~\cdots~ j_r\end{smallmatrix}\end{pmatrix}\right).\]
  For any subset $\{s_1,\ldots,s_r\}$ of $\{1,\ldots,l\}$ that is different from $\{1,\ldots,r\}$, we may assume, without loss of generality, that $1 \leq s_1 < \cdots < s_k \leq r < s_{k+1} < \cdots < s_r \leq l$; in this case, it is obvious that
  \[t_{s_1} + \cdots + t_{s_k} + (r-k)t' \geq \tau + 1,\]
  where $0 \leq k \leq r-1$. It is evident that
  \[\varphi^{\tau+1} \mid \det\left(A\begin{pmatrix}\begin{smallmatrix}s_1~\cdots ~s_r\\ j_1~\cdots~ j_r\end{smallmatrix}\end{pmatrix}\right).\]
  It follows that any $r\times r$ minor of $A$ is divisible by $\varphi^{\tau+1}$. This contradicts the fact that $d_r(A) = f_1\cdots f_r \varphi^{\tau}$. Therefore, the assertion holds. For any given two integers $n$ (with $n\in \{r+1,\ldots,l\}$) and $j_n$ (with $j_n\in \{1,\ldots,l\} \setminus \{j_1,\ldots,j_r\}$), we obtain, in the indicated column order,
  \[\det\left(A\begin{pmatrix}\begin{smallmatrix}1~\cdots ~~r ~ n\\ j_1~\cdots~ j_r ~ j_n\end{smallmatrix}\end{pmatrix}\right) = f_1\cdots f_r f_n \varphi^{\tau+t'} \cdot \det\left(G\begin{pmatrix}\begin{smallmatrix}1~\cdots ~~r ~ n\\ j_1~\cdots~ j_r ~ j_n\end{smallmatrix}\end{pmatrix}\right).\]
  Combining $d_{r+1}(A) = f_1\cdots f_{r+1}\varphi^{\tau+t_{r+1}}$ and $t_{r+1} > t'$, we get
  \[\varphi \mid \det\left(G\begin{pmatrix}\begin{smallmatrix}1~\cdots ~~r ~ n\\ j_1~\cdots~ j_r ~ j_n\end{smallmatrix}\end{pmatrix}\right).\]
  According to Lemma~\ref{lemma-Lu25Theory-2}, we have $\rank(\psi_{pq}(G))=r$.

  If $t_r = t'$, consider first the case $r\geq2$ and $t_{r-1} < t_r = t'$. In this case, we assert that there exists at least one integer $N$ (with $N\in \{r, r+1, \ldots, l\}$) such that the rank of the matrix formed by the first $r-1$ rows and the $N$-th row of $\psi_{pq}(G)$ is $r$. If otherwise, then for every $N\in \{r,\ldots,l\}$ and any subset $\{j_1,\ldots,j_r\}$ of $\{1,\ldots,l\}$ with $1 \leq j_1 < \cdots < j_r \leq l$, we have
  \[ \varphi \mid \det\left(G\begin{pmatrix}\begin{smallmatrix}1~\cdots ~~r-1~N\\ j_1~\cdots~j_{r-1} ~ j_r\end{smallmatrix}\end{pmatrix}\right).\]
  Since $A = \Lambda G$, we have
  \[\det\left(A\begin{pmatrix}\begin{smallmatrix}1~\cdots ~~ r-1~N\\ j_1~\cdots~j_{r-1} ~ j_r\end{smallmatrix}\end{pmatrix}\right) = f_1\cdots f_{r-1} f_N \varphi^{t_1+\cdots+t_{r-1}+t'} \cdot \det\left(G\begin{pmatrix}\begin{smallmatrix}1~\cdots ~~r-1~N\\ j_1~\cdots~j_{r-1} ~ j_r\end{smallmatrix}\end{pmatrix}\right).\]
  Hence,
  \[\varphi^{t_1+\cdots+t_{r-1}+t'+1} \mid \det\left(A\begin{pmatrix}\begin{smallmatrix}1~\cdots ~r-1~N\\ j_1~\cdots~j_{r-1} ~ j_r\end{smallmatrix}\end{pmatrix}\right).\]
  For any subset $\{s_1,\ldots,s_{r-1},s_r\}$ of $\{1,\ldots,l\}$ that does not contain all of $1,\ldots,r-1$, we may arrange its elements as $1 \leq s_1 < \cdots < s_k \leq r-1 < s_{k+1} < \cdots < s_{r-1} < s_r \leq l$, where $0 \leq k \leq r-2$. Since $t_{r-1} < t'$, we have
  \[t_{s_1} + \cdots + t_{s_k} + (r-k)t' \geq t_1+\cdots+t_{r-1}+ t' + 1.\]
  This gives rise to
  \[\varphi^{t_1+\cdots+t_{r-1}+ t' + 1} \mid \det\left(A\begin{pmatrix}\begin{smallmatrix}s_1~\cdots ~s_r\\ j_1~\cdots~ j_r\end{smallmatrix}\end{pmatrix}\right).\]
  It follows that any $r\times r$ minor of $A$ is divisible by $\varphi^{t_1+\cdots+t_{r-1}+ t' + 1}$. This contradicts the fact that $d_r(A) = f_1\cdots f_r \varphi^{t_1+\cdots+t_{r-1}+ t'}$. As a consequence, the assertion holds. For any given two integers $N_1$ (with $N_1\in \{r, r+1,\ldots,l\} \setminus \{N\}$) and $j_{*}$ (with $j_{*}\in \{1,\ldots,l\} \setminus \{j_1,\ldots,j_r\}$), we obtain, in the indicated row and column order,
  \[\det\left(A\begin{pmatrix}\begin{smallmatrix}1~\cdots ~~r-1 ~ N~N_1\\ j_1~\cdots~ j_{r-1} ~ j_r ~ j_{*}\end{smallmatrix}\end{pmatrix}\right) = f_1\cdots f_{r-1} f_N f_{N_1} \varphi^{t_1+\cdots+t_{r-1}+2t'} \cdot \det\left(G\begin{pmatrix}\begin{smallmatrix}1~\cdots ~~r-1 ~ N~N_1\\ j_1~\cdots~ j_{r-1} ~ j_r ~ j_{*}\end{smallmatrix}\end{pmatrix}\right).\]
  Combining $d_{r+1}(A) = f_1\cdots f_{r+1}\varphi^{t_1+\cdots+t_{r-1}+t_r+t_{r+1}}$ and $t_{r+1} > t'$, we have
  \[\varphi \mid \det\left(G\begin{pmatrix}\begin{smallmatrix}1~\cdots ~~r-1 ~ N~N_1\\ j_1~\cdots~ j_{r-1} ~ j_r ~ j_{*}\end{smallmatrix}\end{pmatrix}\right).\]
  Based on Lemma~\ref{lemma-Lu25Theory-2}, we get $\rank(\psi_{pq}(G))=r$.

  In the remaining cases put $\tau=\sum_{i=1}^r t_i$. Since $\varphi^{\tau+1}\nmid d_r(A)$, some $r\times r$ minor of $A$ is not divisible by $\varphi^{\tau+1}$. It must use all rows with $t_i<t'$, so its counterpart in $G$ is prime to $\varphi$. Each additional row contributes $\varphi^{t'}$ from $\Lambda$, so $\varphi^{\tau+t_{r+1}}\mid d_{r+1}(A)$ gives $\rank(\psi_{pq}(G))=r$ as above.
 \end{proof}

\begin{lemma}\label{lemma-0904-1}
 Let
 \[A = \diag\{\varphi^{t_1},\ldots,\varphi^{t_r},\varphi^{t'},\ldots,\varphi^{t'}\} \cdot U \cdot \diag\{1,\ldots,1,\underbrace{\varphi,\ldots,\varphi}_{l-r}\},\]
 where $r$ is an integer with $0 \leq r \leq l-1$, $t_1,\ldots,t_r,t'$ are integers with $0\leq t_1 \leq \cdots \leq t_r \leq t'$ ($t'\geq0$ if $r=0$), and $U\in K[x]^{l\times l}$ is a unimodular matrix. If $d_i(A) = \varphi^{t_1+\cdots+t_i}$ and $J_i(A) = K[x,y]$ for $i=1,\ldots,r$, then
 \[A\sim \diag\{\varphi^{t_1},\ldots,\varphi^{t_r},\varphi^{t'+1},\ldots,
 \varphi^{t'+1}\}.\]
\end{lemma}

\begin{proof}
 If $r=0$, then $A=\varphi^{t'+1}U$. Assume $r>0$. Since $U$ is unimodular, we have
 \[\varphi^{t'+1}A^{-1} = \diag\{\varphi,\ldots,\varphi,\underbrace{1,\ldots,1}_{l-r}\} \cdot U^{-1} \cdot \diag\{\varphi^{t'-t_1},\ldots,\varphi^{t'-t_r},\underbrace{1,\ldots,1}_{l-r}\} \in K[x,y]^{l\times l}.\]
 The above equation and the adjugate formula show that $d_l(A)\mid \varphi^{t'+1} d_{l-1}(A)$. Assume that the Smith normal form of $A$ is $S_A = \diag\{\varphi^{s_1},\ldots,\varphi^{s_l}\}$, where $0\leq s_1 \leq \cdots \leq s_l$, and $s_i = t_i$ for $1\leq i \leq r$. It follows from $\frac{d_l(A)}{d_{l-1}(A)} \mid \varphi^{t'+1}$ that $s_i \leq t'+1$ for $i=1,\ldots,l$. Then $(l-r)(t'+1) = \sum_{i=r+1}^{l}s_i \leq s_{r+1} + (l-r-1)(t'+1)$. Hence $s_{r+1} \geq t'+1$, so $s_i = t'+1$ for $r+1 \leq i \leq l$. Therefore,
  \[S_A = \diag\{\varphi^{t_1},\ldots,\varphi^{t_r},\varphi^{t'+1},\ldots,
 \varphi^{t'+1}\}.\]
 Next, we proceed to prove that $A\sim S_A$. In light of the order relations among $t_1,\ldots,t_r,t'$, we partition the entire proof into three parts.

 \textbf{First part:} If $t_1=\cdots=t_r = t'$, then the conclusion is obvious.

 \textbf{Second part:} If $t_r<t'$, then set $U_1\in K[x]^{r\times l}$ to be the matrix formed by the first $r$ rows of $U$. Clearly, $U_1$ is a ZLP matrix. Assume that $a_1,a_2,\ldots,a_{N}\in K[x]$ are all the $r\times r$ minors of $U_1$, where $a_1$ is the determinant of the matrix formed by the first $r$ columns of $U_1$, and $N = \binom{l}{r}$. Then $\langle a_1,a_2,\ldots,a_{N} \rangle = K[x]$. Let $B_1 = U_1\cdot \diag\{1,\ldots,1,\varphi,\ldots,\varphi\}$ and $\theta = \min\{r,l-r\}$. Then $a_1,\varphi a_2, \ldots, \varphi^\theta a_N$ are all the $r\times r$ minors of $B_1$, i.e., $I_r(B_1) = \langle a_1,\varphi a_2, \ldots, \varphi^\theta a_{N}\rangle$. Since $d_r(A) = \varphi^{t_1+\cdots+t_r}$, the $r\times r$ minors of $B_1$ are precisely the $r\times r$ reduced minors of $A$ obtained from its first $r$ rows. Thus, $\{a_1,\varphi a_2, \ldots, \varphi^\theta a_{N}\}$ is a part of the set $\mathcal{G}$ formed by all the $r\times r$ reduced minors of $A$, where $\langle \mathcal{G} \rangle = J_r(A)$. We assert that $I_r(B_1) = K[x,y]$. If otherwise, there exists a point $(x_0,y_0)\in \overline{K}^2$ such that $ (x_0,y_0)\in \mathds{V}(I_r(B_1))$. This yields that $a_1(x_0) = \varphi(x_0,y_0) = 0$. Let $B = U \cdot \diag\{1,\ldots,1,\varphi,
 \ldots,\varphi\}$. Then $A = \diag\{\varphi^{t_1},\ldots,\varphi^{t_r},\varphi^{t'},\ldots,\varphi^{t'}\} \cdot B$. For any given $g\in \mathcal{G} \setminus \{a_1,\varphi a_2, \ldots, \varphi^\theta a_{N}\}$, there exist two strictly increasing index sets $\{s_1,\ldots,s_r\}$ (with $1 \leq s_1 < \cdots < s_k \leq r < s_{k+1} < \cdots < s_r \leq l$) and $\{j_1,\ldots,j_r\}$ (with $1 \leq j_1 < \cdots < j_r \leq l$) such that
 \[\det\left(A\begin{pmatrix}\begin{smallmatrix}
 s_1 & \cdots & s_r \\ j_1 & \cdots & j_r \end{smallmatrix}\end{pmatrix}\right) = d_r(A) \cdot g = \varphi^{t_{s_1}+ \cdots + t_{s_k}+(r-k)t'} \det\left(B\begin{pmatrix}\begin{smallmatrix}s_1 & \cdots & s_r \\ j_1 & \cdots & j_r\end{smallmatrix}\end{pmatrix}\right),\]
 where $k$ is an integer with $0\leq k \leq r-1$. Since $t_r < t'$, we have
 \[t_{s_1}+ \cdots + t_{s_k}+(r-k)t' \geq t_1+\cdots+t_r +1.\]
 This shows that $\varphi \mid g$. Thus, $g(x_0,y_0) = 0$. It follows that $(x_0,y_0)\in \mathds{V}(J_r(A))$. This contradicts the fact that $J_r(A) = K[x,y]$. Therefore, the assertion holds. According to the Quillen--Suslin Theorem, there exists a unimodular matrix $V\in K[x,y]^{l\times l}$ such that $B_1V = (\mathbf{I}_r,0_{r\times (l-r)})$. Then
 \[ AV = \begin{pmatrix}\begin{smallmatrix}
	\varphi^{t_1} & &  &  &  &  \\
	& \ddots & & & & \\
	&        & & & & \\
	&  & \varphi^{t_r} & &  &  \\
	\varphi^{t'}v_{r+1,1} & \cdots & \varphi^{t'}v_{r+1,r}
    & \varphi^{t'}v_{r+1,r+1} & \cdots & \varphi^{t'}v_{r+1,l} \\
	\vdots & \ddots & \vdots & \vdots & \ddots & \vdots \\
	&  & & & & \\
	\varphi^{t'}v_{l,1} & \cdots & \varphi^{t'}v_{l,r} &
    \varphi^{t'}v_{l,r+1} & \cdots &
    \varphi^{t'}v_{l,l}\end{smallmatrix}\end{pmatrix},\]
 where $v_{ij}\in K[x,y]$ with $r+1 \leq i \leq l$ and $1 \leq j \leq l$. Since $t_1\leq \cdots \leq t_r < t'$,
 \[ A \sim \begin{pmatrix}\begin{smallmatrix}
	\varphi^{t_1} & &  &  &  &  \\
	& \ddots & & & & \\
	&        & & & & \\
	&  & \varphi^{t_r} & &  &  \\
	&   &  & \varphi^{t'}v_{r+1,r+1} & \cdots &
      \varphi^{t'}v_{r+1,l} \\
	 &  &  & \vdots & \ddots & \vdots \\
	&  & & & & \\
    &   &  & \varphi^{t'}v_{l,r+1} & \cdots &
    \varphi^{t'}v_{l,l}\end{smallmatrix}\end{pmatrix}\]
 follows via a finite number of elementary row operations. Let $C = \begin{pmatrix} v_{r+1,r+1} & \cdots & v_{r+1,l} \\ \vdots & \ddots & \vdots \\ v_{l,r+1} & \cdots & v_{l,l}\end{pmatrix}$, where $C\in K[x,y]^{(l-r)\times (l-r)}$. Then
 \[A\sim \diag\{\varphi^{t_1},\ldots,\varphi^{t_r},\varphi^{t'},
 \ldots,\varphi^{t'}\}\cdot \begin{pmatrix} \mathbf{I}_r &  \\ & C\end{pmatrix}.\]
 Based on Lemma~\ref{lemma-Lu2025-01}, we have $d_i(C) = \varphi^i$ for $i=1,\ldots,l-r$. It follows from $\varphi\mid d_1(C)$ that there exists $C_1\in K[x,y]^{(l-r)\times (l-r)}$ such that $C = \varphi \cdot C_1$. Since $\det(C) \doteq \varphi^{l-r}$, it is easy to verify that $C_1$ is unimodular. Therefore, it can be concluded that
 \[A\sim \diag\{\varphi^{t_1},\ldots,\varphi^{t_r},
 \varphi^{t'+1},\ldots,\varphi^{t'+1}\} = S_A.\]

 \textbf{Third part:} If there exists an integer $\kappa$ with $1 \leq \kappa \leq r-1$ such that $t_1\leq \cdots \leq t_\kappa < t_{\kappa+1} = \cdots = t_r = t'$, let $P$ consist of the first $\kappa$ rows of $U\diag\{\mathbf I_r,\varphi\mathbf I_{l-r}\}$. At a common zero of its maximal minors, $\varphi$ must vanish since $U$ is unimodular. All other reduced $\kappa\times\kappa$ minors of $A$ would then vanish as well, contradicting $J_\kappa(A)=K[x,y]$. As above, we obtain
 \[A\sim \diag\{\varphi^{t_1},\ldots,\varphi^{t_\kappa},\varphi^{t_{\kappa+1}},
 \ldots,\varphi^{t_{\kappa+1}}\}\cdot \begin{pmatrix} \mathbf{I}_\kappa &  \\ & D\end{pmatrix},\]
 where $D\in K[x,y]^{(l-\kappa)\times (l-\kappa)}$. Using Lemma~\ref{lemma-Lu2025-01} again, we get
 \[d_i(D) = \left\{\begin{array}{ll}
	1, &  1 \leq i \leq r-\kappa;\\
	\varphi^{i-(r-\kappa)}, & r-\kappa+1 \leq i \leq l-\kappa.
  \end{array}\right.\]
 It follows from $\varphi \nmid d_{r - \kappa}(D)$ and $\varphi\mid d_{r - \kappa +1}(D)$ that $\rank(\psi_{pq}(D)) = r - \kappa$. Applying Lemma~\ref{lemma-Lu25Theory-1}, there is a unimodular matrix $V_1\in K[x]^{(l-\kappa)\times (l-\kappa)}$ such that
 \[D = V_1\cdot \diag\{\underbrace{1,\ldots,1}_{r - \kappa},\underbrace{\varphi,\ldots,\varphi}_{l-r}\}\cdot D_1,\]
 where $D_1\in K[x,y]^{(l-\kappa)\times (l-\kappa)}$. The equation $\det(D) \doteq \varphi^{l-r}$ gives that $D_1$ is unimodular. This yields that
 \[ D\sim \diag\{\underbrace{1,\ldots,1}_{r - \kappa},\underbrace{\varphi,\ldots,\varphi}_{l-r}\}.\]
 It follows that
 \[A\sim \diag\{\varphi^{t_1},\ldots,\varphi^{t_\kappa},\varphi^{t_{\kappa+1}},
 \ldots,\varphi^{t_{r}},\varphi^{t'+1},\ldots,\varphi^{t'+1}\} = S_A.\]

 Combining the foregoing three parts, we conclude that $A\sim S_A$.
\end{proof}

\begin{lemma}\label{lemma-0904-2}
 Let $F\in K[x,y]^{l\times l}$ with $\rank(\psi_{pq}(F)) = r$, where $r$ is an integer with $0\leq r \leq l-1$. Let
 \[S_F = \diag\{\underbrace{1,\ldots,1}_{r},\varphi^{t_{r+1}},
 \ldots,\varphi^{t_l}\}\]
 be the Smith normal form of $F$, where $t_{r+1},\ldots,t_l$ are integers with $1\leq t_{r+1} \leq \cdots \leq t_l$. Then there exists $F_1\in K[x,y]^{l\times l}$ such that
 \[F\sim \diag\{\underbrace{1,\ldots,1}_{r},\varphi,\ldots,\varphi\} \cdot F_1.\]
 If $J_i(F) = K[x,y]$ for $i=1,\ldots,l$, then the Smith normal form of $F_1$ is
 \[\diag\{1,\ldots,1,\varphi^{t_{r+1}-1},\ldots,\varphi^{t_l-1}\}.\]
\end{lemma}

\begin{proof}
 Based on Lemma~\ref{lemma-Lu25Theory-1}, there exists $F_1\in K[x,y]^{l\times l}$ such that
 \[F\sim \diag\{1,\ldots,1,\underbrace{\varphi,\ldots,\varphi}_{l-r}\} \cdot F_1.\]
 Fix any such $F_1$. If $r=0$, then $d_i(F)=\varphi^i d_i(F_1)$ and we are done. If $t_{r+1}=1$, then it follows from $\varphi \cdot d_{r+1}(F_1) \mid d_{r+1}(F)$ that $d_{r+1}(F_1) = 1$. In this case take $N_1=0$ and interpret \eqref{lemma-0904-equ-4} below as an empty product times $F_1$. If $t_{r+1} > 1$, by Lemma~\ref{lemma-Lu25Theory-3} we have $\rank(\psi_{pq}(F_1))=r$. Using Lemma~\ref{lemma-Lu25Theory-1} again, there is a unimodular matrix $U_1\in K[x]^{l\times l}$ such that
 \begin{equation}\label{lemma-0904-equ-1}
  F_1 = U_1\cdot \diag\{1,\ldots,1,\underbrace{\varphi,\ldots,\varphi}_{l-r}\}\cdot F_{11},
 \end{equation}
 where $F_{11}\in K[x,y]^{l\times l}$. Here and below, the subscript $jj$ denotes the pair $(j,j)$. Let
 \[A_1 = \diag\{1,\ldots,1,\varphi,\ldots,\varphi\} \cdot U_1 \cdot \diag\{1,\ldots,1,\varphi,\ldots,\varphi\}.\]
 Since $F \sim A_1F_{11}$, it follows from the Cauchy--Binet formula that  $d_i(A_1) \mid d_i(F) = 1$ for $i=1,\ldots,r$. Then $d_i(A_1) = d_i(F)$, where $i=1,\ldots,r$. As $J_i(F) = K[x,y]$ for $i=1,\ldots,r$, Lemma~\ref{Liu24-lem-3} ensures that $J_i(A_1) = J_i(F_{11}) = K[x,y]$, where $i=1,\ldots,r$. According to Lemma~\ref{lemma-0904-1}, we have
 \[A_1\sim \diag\{1,\ldots,1,\varphi^{2},\ldots,\varphi^{2}\}.\]
 This implies that there exists a unimodular matrix $U_{11}\in K[x,y]^{l\times l}$ such that
 \begin{equation}\label{lemma-0904-equ-2}
  F\sim \diag\{1,\ldots,1,\varphi^{2},\ldots,\varphi^{2}\} \cdot U_{11} \cdot F_{11}.
 \end{equation}
 Let $F_2 = U_{11}F_{11}$ and $N_1 = t_{r+1}-1$. After $N_1$ such steps in total, we obtain
 \begin{equation}\label{lemma-0904-equ-3}
  F\sim \diag\{1,\ldots,1,\varphi^{t_{r+1}},\ldots,
 \varphi^{t_{r+1}}\} \cdot U_{N_1N_1} \cdot F_{N_1N_1},
 \end{equation}
 where $U_{N_1N_1}\in K[x,y]^{l\times l}$ is a unimodular matrix and $F_{N_1N_1}\in K[x,y]^{l\times l}$. Let $F_{N_1+1} = U_{N_1N_1} \cdot F_{N_1N_1}$ and $\Lambda_1 = \diag\{1,\ldots,1,\underbrace{\varphi,\ldots,\varphi}_{l-r}\}$. Combining Equations from \eqref{lemma-0904-equ-1} to~\eqref{lemma-0904-equ-3}, we have
 \begin{equation}\label{lemma-0904-equ-4}
  F_1 = (U_1\Lambda_1 U_{11}^{-1}) \cdot (U_2 \Lambda_1 U_{22}^{-1})  \cdots (U_{N_1}\Lambda_1U_{N_1N_1}^{-1}) \cdot F_{N_1+1},
 \end{equation}
 where $U_j\in K[x]^{l\times l}$ and $U_{jj}\in K[x,y]^{l\times l}$ are unimodular matrices, and $j=1,\ldots,N_1$. Based on the Cauchy--Binet Formula, Equation~\eqref{lemma-0904-equ-4} shows that
 \begin{equation}\label{lemma-0904-equ-5}
  \varphi^{N_1}\mid d_{r+1}(F_1).
 \end{equation}
 Since $F\sim \diag\{1,\ldots,1,\varphi,\ldots,\varphi\} \cdot F_1$ and $d_{r+1}(F) = \varphi^{t_{r+1}}$, we have
 \begin{equation}\label{lemma-0904-equ-6}
  d_{r+1}(F_1) \mid \varphi^{N_1}.
 \end{equation}
 Combining Equations~\eqref{lemma-0904-equ-5} and~\eqref{lemma-0904-equ-6}, we obtain
 \begin{equation}\label{lemma-0904-equ-7}
  d_{r+1}(F_1) = \varphi^{N_1} = \varphi^{t_{r+1}-1}.
 \end{equation}

 If $r=l-1$, this suffices since $d_i(F_1)\mid d_i(F)=1$ for $i\leq r$. Assume $r\leq l-2$. Now, we prove that $d_{r+2}(F_1) =  \varphi^{t_{r+1}+t_{r+2}-2}$. It is easy to check that
 \[d_{r+2}(F_1) \mid  \varphi^{t_{r+1}+t_{r+2}-2}.\]
 If $t_{r+2} = t_{r+1}$, then it follows from Equation~\eqref{lemma-0904-equ-4} that
 \[\varphi^{2N_1} \mid d_{r+2}(F_1).\]
 Since $N_1 = t_{r+1} - 1$ and $t_{r+1} = t_{r+2}$, we get $d_{r+2}(F_1) =  \varphi^{t_{r+1}+t_{r+2}-2}$. If $t_{r+1} < t_{r+2}$, then we can use the above method to prove that
 \begin{equation}\label{lemma-0904-equ-8}
  F_{N_1+1} = (U_{N_1+1}\Lambda_2 U_{N_1+1,N_1+1}^{-1}) \cdot (U_{N_1+2} \Lambda_2 U_{N_1+2,N_1+2}^{-1})  \cdots (U_{N_2}\Lambda_2 U_{N_2N_2}^{-1}) \cdot F_{N_2+1},
 \end{equation}
 where $U_j\in K[x]^{l\times l}$ and $U_{jj}\in K[x,y]^{l\times l}$ are unimodular matrices for $j=N_1+1,\ldots,N_2$, $\Lambda_2 = \diag\{1,\ldots,1,1,
 \underbrace{\varphi,\ldots,\varphi}_{l-r-1}\}$, $F_{N_2+1}\in K[x,y]^{l\times l}$ and $N_2 = N_1 + t_{r+2} - t_{r+1}$. Combining Equations~\eqref{lemma-0904-equ-4} and~\eqref{lemma-0904-equ-8}, we have
 \begin{equation}\label{lemma-0904-equ-9}
 \varphi^{2N_1+(N_2-N_1)}\mid d_{r+2}(F_1).
 \end{equation}
 As $N_1+N_2 =  t_{r+1}+t_{r+2}-2$, we get $d_{r+2}(F_1) = \varphi^{t_{r+1}+t_{r+2}-2}$. At each step the current diagonal factor has the same determinantal divisors as $F$ up to the rank given by Lemma~\ref{lemma-Lu25Theory-3}. Thus the same Cauchy--Binet argument and Lemma~\ref{Liu24-lem-3} allow us to apply Lemma~\ref{lemma-0904-1}. In the analogue of \eqref{lemma-0904-equ-9} for order $i>r$, each diagonal position $j$ with $r<j\leq i$ contributes a factor $\varphi$ in precisely the first $t_j-1$ steps. Applying the same method, we conclude that
 \[d_i(F_1) = \varphi^{(t_{r+1}+\cdots+t_{i})-(i-r)}~\text{ for } ~ i=r+1,\ldots,l.\]
 Clearly, $d_i(F_1) = 1$ for $i=1,\ldots,r$. Then the Smith normal form of $F_1$ is
 \[S_{F_1} =  \diag\{1,\ldots,1,\varphi^{t_{r+1}-1},\ldots,\varphi^{t_l-1}\}.\]
\end{proof}

\begin{lemma}[\cite{Lu2025Smith}]\label{lem-Lu25LAA-2}
 Let $f,v_1,v_2\in K[x]$ with $\gcd(f,v_1,v_2)=1$, where $f \neq 0$. Then there exists $h\in K[x]$ such that $\gcd(f,v_1+hv_2) = 1$.
\end{lemma}

\begin{lemma}\label{lemma-Lu25Theory-5}
 Let
 \[ A = A_0 \cdot \diag\{1,\ldots,1,\underbrace{\varphi,\ldots,\varphi}_{l-r}\},\]
 where $A_0\in K[x]^{l\times l}$ satisfies $\det(A_0) \neq 0$, and $r$ is an integer with $1 \leq r \leq l-1$. If $I_1(A) = K[x,y]$, then
 \[A \sim
	\begin{pmatrix}
		1 & 0_{1\times (l-1)} \\
		0_{(l-1)\times 1} & A'
	\end{pmatrix},\]
 where $A' \in K[x,y]^{(l-1) \times (l-1)}$.
\end{lemma}

\begin{proof}
 Let $A_0 = (A_1,A_2)$, where $A_1\in K[x]^{l\times r}$ and $A_2\in K[x]^{l\times (l-r)}$. Without loss of generality, we assume that the Smith normal form of $A_1$ is
 \[S_{A_1} = \begin{pmatrix}\begin{smallmatrix}f_1 &   &   &   \\  &  f_2 &  &  \\ &  & \ddots &  \\  &  &  &  f_r \\ &   &   &   \\ &   &   & \end{smallmatrix}\end{pmatrix},\]
 where $f_i\in K[x] \setminus \{0\}$ for $i=1,\ldots,r$ and $f_1\mid f_2\mid \cdots \mid f_r$. Then there exist two unimodular matrices $U_1\in K[x]^{l\times l}$ and $V_1\in K[x]^{r\times r}$ such that $U_1A_1V_1 = S_{A_1}$. Let $B = U_1 A \cdot \begin{pmatrix}V_1 & \\ & \mathbf{I}_{l-r} \end{pmatrix}$. Then
 \[ B = \begin{pmatrix} f_1 &   &   &  & \varphi b_{1,r+1} & \cdots & \varphi b_{1l} \\  &  f_2 &  &  & \varphi b_{2,r+1} & \cdots & \varphi b_{2l} \\ &  & \ddots &  & \vdots & \ddots & \vdots \\  &  &  &  f_r & \varphi b_{r,r+1} & \cdots & \varphi b_{rl} \\ &   &   &   & \vdots & \ddots & \vdots  \\ &   &   &  & \varphi b_{l,r+1} & \cdots & \varphi b_{ll} \end{pmatrix},\]
 where $b_{ij}\in K[x]$ for $1\leq i \leq l$ and $r+1 \leq j \leq l$. It follows from $B\sim A$ that $I_1(B)=K[x,y]$. Let
 \[B_1 = \begin{pmatrix} b_{2,r+1} & \cdots & b_{2l} \\ \vdots & \ddots & \vdots
         \\ b_{l,r+1} & \cdots & b_{ll} \end{pmatrix},\]
 where $B_1\in K[x]^{(l-1)\times (l-r)}$. Suppose that the Smith normal form of $B_1$ is
 \[S_{B_1} = \begin{pmatrix}\begin{smallmatrix}b_1 &   &   &   \\  &  b_2 &  &  \\ &  & \ddots &  \\  &  &  &  b_{l-r} \\ &   &   &   \\ &   &   & \end{smallmatrix}\end{pmatrix},\]
 where $b_i\in K[x]$ for $i=1,\ldots,l-r$ and $b_1\mid b_2\mid \cdots \mid b_{l-r}$. Then there exist two unimodular matrices $U_2\in K[x]^{(l-1)\times (l-1)}$ and $V_2\in K[x]^{(l-r)\times (l-r)}$ such that $U_2B_1V_2 = S_{B_1}$. Let
 \[C = \begin{pmatrix}1 & \\ & U_2 \end{pmatrix} \cdot B \cdot \begin{pmatrix}
       \mathbf{I}_r  &   \\  & V_2 \end{pmatrix}.\]
 Then $C\sim B$. Let
 \[ C = \begin{pmatrix}
   f_1 &    0      & \cdots & 0 & \varphi c_1 & \cdots & \varphi c_{l-r} \\
    0  & f_2e_{11} & \cdots & f_re_{1,r-1} & \varphi b_1 &   &   \\
\vdots & \vdots    & \vdots & \vdots &   & \ddots &  \\
\vdots & \vdots    & \vdots & \vdots &   &   & \varphi b_{l-r} \\
\vdots & \vdots    & \vdots & \vdots  &   &   &    \\
    0  & f_2e_{l-1,1}  & \cdots & f_re_{l-1,r-1} &  &  &
 \end{pmatrix},\]
 where $c_1,\ldots,c_{l-r}\in K[x]$, and $e_{ij}\in K[x]$ for $1\leq i \leq l-1$ and $1 \leq j \leq r-1$. It follows from $C\sim B$ that $I_1(C) = K[x,y]$. By combining that $f_1\mid f_i$ for $i=2,\ldots,r$ and that $b_1\mid b_j$ for $j=2,\ldots,l-r$, we have $\langle f_1, \varphi c_1,\ldots, \varphi c_{l-r}, \varphi b_1 \rangle = K[x,y]$. This implies that
 \[\langle f_1, \varphi \rangle = K[x,y] ~ \text{ and } ~ \langle f_1, c_1,\ldots, c_{l-r}, b_1 \rangle = K[x].\]
 Assume that $\gcd(c_2,\ldots,c_{l-r},b_1) = g$, where $g\in K[x]$. Then there exist $g_1,g_2,\ldots$, $g_{l-r}\in K[x]$ such that
 \[g_1b_1+g_2c_2+\cdots+g_{l-r}c_{l-r} = g.\]
 Clearly, $\gcd(f_1,c_1,g) = 1$. According to Lemma~\ref{lem-Lu25LAA-2}, there exists $h\in K[x]$ such that $\gcd(f_1,c_1+hg) = 1$. We construct the following matrices
 \[ U_3 = \begin{pmatrix}
   1 &  hg_1    &   \\
     &    1     & \\
     &          & \mathbf{I}_{l-2}
 \end{pmatrix} ~ \text{ and } ~
 V_3 = \begin{pmatrix}
   \mathbf{I}_{r} &          &     &        &     \\
                  & 1        &     &        &     \\
                  & hg_2     &  1  &        &     \\
                  & \vdots   &     & \ddots &     \\
                  & hg_{l-r} &     &        &  1
 \end{pmatrix}.\]
 Then $U_3,V_3\in K[x]^{l\times l}$ are unimodular matrices. For $l-r=1$, take $g=b_1$, $g_1=1$ and $V_3=\mathbf I_l$. Let $D = U_3 C V_3$. Then $D\sim C$ and
 \[ D = \begin{pmatrix}
   f_1 & f_2e_{11} hg_1 & \cdots & f_re_{1,r-1}hg_1 & \varphi (c_1+hg) &  \varphi c_2 & \cdots & \varphi c_{l-r} \\
    0  & f_2e_{11} & \cdots & f_re_{1,r-1} & \varphi b_1 &   &   & \\
\vdots & \vdots    & \vdots & \vdots & \varphi b_2hg_2  & \varphi b_2 &  & \\
\vdots & \vdots    & \vdots & \vdots & \vdots  & & \ddots &  \\
\vdots & \vdots    & \vdots & \vdots & \varphi b_{l-r}hg_{l-r}  &  &  & \varphi b_{l-r} \\
\vdots & \vdots    & \vdots & \vdots  &   &   &    \\
    0  & f_2e_{l-1,1}  & \cdots & f_re_{l-1,r-1} &  &  &
 \end{pmatrix}.\]
 Since $\langle f_1, \varphi \rangle = K[x,y]$ and $\gcd(f_1,c_1+hg) = 1$, we have $\langle f_1, \varphi(c_1+hg) \rangle = K[x,y]$. This implies that the first row of $D$ is a unimodular vector. Using the Quillen--Suslin Theorem, there exist two unimodular matrices $U_4, V_4\in K[x,y]^{l\times l}$ such that
 \[U_4DV_4 = \begin{pmatrix} 1 & \\  & A'\end{pmatrix},\]
 where $A'\in K[x,y]^{(l-1)\times (l-1)}$. Therefore, $A\sim \begin{pmatrix} 1 & \\  & A'\end{pmatrix}$.
\end{proof}

\begin{lemma}\label{N_version_lemma_1}
 Let $F\in K[x,y]^{l\times l}$ with $\rank(\psi_{pq}(F)) = r$ and $\det(F) = f\varphi^{l-r}$, where $r$ is an integer with $0 \leq r \leq l-1$ and $f\in K[x] \setminus \{0\}$. If $J_i(F) = K[x,y]$ for $i=1,\ldots,l$, then
 \[ F\sim \diag\{f_1,\ldots,f_r,f_{r+1}\varphi, \ldots, f_l\varphi\},\]
 where $f_1,\ldots,f_l\in K[x]$ satisfy $f_1\mid \cdots \mid f_l$ and $f \doteq f_1\cdots f_l$.
\end{lemma}

\begin{proof}
 We divide the proof into two parts.

 \textbf{First}, we prove that there exists a unimodular matrix $U\in K[x]^{l\times l}$ such that
 \[F \sim \diag\{f_1,\ldots,f_r,f_{r+1},\ldots,f_l\} \cdot U \cdot \diag\{1,\ldots,1,\varphi,\ldots,\varphi\}.\]
 By Theorem~\ref{PFT}, there are $F_1,F_2\in K[x,y]^{l\times l}$ such that $F = F_1F_2$, where $\det(F_1) = f$ and $\det(F_2) = \varphi^{l-r}$. This shows that $\gcd(\det(F_1),\det(F_2))=1$. As $J_i(F) = K[x,y]$, it follows from Lemma~\ref{Lu24_lemma-On} that $J_i(F_1)= K[x,y]$, where $i=1,\ldots,l$. Assume that the Smith normal form of $F_1$ is $S_1 = \diag\{f_1,\ldots,f_l\}$, where $f_1\mid \cdots \mid f_l$ and $f \doteq f_1\cdots f_l$. Using Lemma~\ref{lem-Lu25LAA-3}, there are two unimodular matrices $U_1,V_1\in K[x,y]^{l\times l}$ such that $F_1 = U_1S_1V_1$. Then $F = U_1S_1V_1F_2$. Since $\psi_{pq}$ is a homomorphism from $K[x,y]^{l\times l}$ to $K(x)^{l\times l}$, we have $\psi_{pq}(F) = \psi_{pq}(F_1) \cdot \psi_{pq}(F_2)$. Since $\det(F_1) = f$, $\psi_{pq}(F_1)$ is invertible over $K(x)$. This implies that $\rank(\psi_{pq}(F_2)) = \rank(\psi_{pq}(F)) =r$. Let $F_3 = V_1F_2$. Then $\rank(\psi_{pq}(F_3)) = r$. Based on Lemma~\ref{lemma-Lu25Theory-1}, there is a unimodular matrix $U\in K[x]^{l\times l}$ such that
 \[F_3 = U\cdot \diag\{1,\ldots,1,\underbrace{\varphi,\ldots,\varphi}_{l-r}\} \cdot V_2,\]
 where $V_2\in K[x,y]^{l\times l}$. It follows from $\det(F_3) \doteq \det(F_2)$ that $V_2$ is a unimodular matrix. This implies that
 \[F \sim \diag\{f_1,\ldots,f_r,f_{r+1},\ldots,f_l\} \cdot U \cdot \diag\{1,\ldots,1,\varphi,\ldots,\varphi\}.\]

 \textbf{Second}, we prove that
 \[\diag\{f_1,\ldots,f_r,f_{r+1},\ldots,f_l\} \cdot U \cdot \diag\{1,\ldots,1,\varphi,\ldots,\varphi\} \sim \diag\{f_1,\ldots,f_r,f_{r+1}\varphi, \ldots, f_l\varphi\}.\]
 Let $A = \diag\{f_1,\ldots,f_r,f_{r+1},\ldots,f_l\} \cdot U \cdot \diag\{1,\ldots,1,\varphi,\ldots,\varphi\}$. It follows from $F\sim A$ that $J_i(A) = K[x,y]$, where $i=1,\ldots,l$. According to Lemma~\ref{lem-Lu25-04-1}, the Smith normal form of $A$ is
 \[S_A = \diag\{f_1,\ldots,f_r,f_{r+1}\varphi, \ldots, f_l\varphi\}.\]
 We prove $A\sim S_A$ by mathematical induction on $l$. When $l=1$, the statement is obviously true. When $l=2$, then $r=0$ or $r=1$. If $r=0$, then
 \[A = \diag\{f_1,f_2\} \cdot U \cdot \diag\{\varphi, \varphi\} \sim \diag\{f_1 \varphi ,f_2 \varphi \}=S_A.\]
 When $r=1$, then $\det(A) \doteq f \varphi$. Lemma~\ref{lem-Lu25LAA-3} guarantees that $A\sim \diag\{f_1,f_2 \varphi\}=S_A$. It follows that the conclusion holds for the case where $l=2$. Assume the conclusion holds for all $l<L$, where $L$ is a positive integer. When $l=L$, then $r=0$ or $1\leq r \leq L-1$. If $r=0$, then
 \[A \sim \diag\{f_1 \varphi,\ldots,f_L\varphi\}=S_A.\]
 If $1\leq r \leq L-1$, then set $A = f_1 \cdot B$, where $B=\diag\{1,\frac{f_2}{f_1},\ldots,\frac{f_l}{f_1}\} \cdot U \cdot \diag\{1,\ldots,1,\varphi,\ldots,\varphi\}$. Since $d_1(A) = f_1$, we have $I_1(B) = J_1(A) = K[x,y]$. Let $B_0 = \diag\{1,\frac{f_2}{f_1},\ldots,\frac{f_l}{f_1}\} \cdot U$. Then $B_0\in K[x]^{l\times l}$ and $B = B_0 \cdot \diag\{1,\ldots,1,\varphi,\ldots,\varphi\}$. Applying Lemma~\ref{lemma-Lu25Theory-5}, there exists $B'\in K[x,y]^{(L-1)\times (L-1)}$ such that
 \[B\sim \begin{pmatrix} 1 & \\  & B'\end{pmatrix}.\]
 Thus, $A\sim f_1 \cdot \begin{pmatrix} 1 & \\  & B'\end{pmatrix}$. Lemma~\ref{lemma-Lu2025-01} gives that
 \[d_i(B') = \left\{\begin{array}{ll}
	\frac{f_2\cdots f_{i+1}}{f_1^i}, & 1 \leq i \leq r-1;\\
	\frac{f_2\cdots f_{i+1}}{f_1^i}\varphi^{i+1-r}
          , & r \leq i \leq L-1.
  \end{array}\right.\]
 Moreover, $J_i(B')=K[x,y]$ for $i=1,\ldots,L-1$. It is easy to see that $\rank(\psi_{pq}(B')) = r-1$, i.e., $0\leq \rank(\psi_{pq}(B')) \leq L-2$. Using Theorem~\ref{PFT} again, there exist $C_1,C_2\in K[x,y]^{(L-1)\times (L-1)}$ such that $B'=C_1C_2$, where $\det(C_1) = \frac{f_2\cdots f_L}{f_1^{L-1}}$ and $\det(C_2) \doteq \varphi^{(L-1)-(r-1)}$. Based on Lemma~\ref{Lu24_lemma-On}, we obtain
 \[ d_i(B') = d_i(C_1)\cdot d_i(C_2), ~ J_i(C_1)=J_i(C_2) = K[x,y],\]
 where $i=1,\ldots,L-1$. By Lemmas~\ref{lem-Lu25LAA-3} and~\ref{lemma-Lu25Theory-1}, there exist a unimodular matrix $V_1\in K[x]^{(L-1)\times (L-1)}$ and $C_3\in K[x,y]^{(L-1)\times (L-1)}$ such that
 \[B'\sim \diag\{\frac{f_2}{f_1},\ldots,\frac{f_r}{f_1},
 \frac{f_{r+1}}{f_1},\ldots,\frac{f_L}{f_1}\}\cdot V_1 \cdot \diag\{\underbrace{1,\ldots,1}_{r-1},\underbrace{\varphi,\ldots,\varphi}_{L-r}\} \cdot C_3.\]
 It is easy to check that $C_3$ is a unimodular matrix. According to the induction hypothesis, we have
 \[B'\sim \diag\{\frac{f_2}{f_1},\ldots,\frac{f_r}{f_1},
 \frac{f_{r+1}}{f_1}\varphi,\ldots,\frac{f_L}{f_1}\varphi\}.\]
 Hence, we derive that $A\sim S_A$.

 As a consequence, $F\sim \diag\{f_1,f_2,\ldots,f_r,f_{r+1}\varphi,\ldots,f_l\varphi\}$.
\end{proof}

\begin{lemma}\label{N_version_lemma_2}
 Let
 \[A = \diag\{f_1\varphi^{t_1},\ldots,f_r\varphi^{t_r},f_{r+1}\varphi^{t'},\ldots,
 f_l\varphi^{t'}\}\cdot U \cdot \diag\{1,\ldots,1,
 \underbrace{\varphi,\ldots,\varphi}_{l-r}\},\]
 where the monic polynomials $f_1,\ldots,f_l\in K[x]\setminus\{0\}$ satisfy $f_1\mid f_2\mid \cdots \mid f_l$, $t_1,\ldots,t_r,t'$ are integers with $0 \leq t_1\leq \cdots \leq t_r \leq t'$ ($t'\geq0$ if $r=0$), $U \in K[x]^{l \times l}$ is a unimodular matrix, and $r$ is an integer with $0 \leq r \leq l-1$. If $d_i(A) = f_1\cdots f_i \varphi^{t_1+\cdots+t_i}$ for $i=1,\ldots,r$, and $J_i(A)=K[x,y]$ for $i=1,\ldots,l$, then
 \[ A \sim \diag\{f_1\varphi^{t_1},\ldots,f_r\varphi^{t_r},
 f_{r+1}\varphi^{t'+1},\ldots,f_l\varphi^{t'+1}\}.\]
\end{lemma}

\begin{remark}
 Compared with Lemma~\ref{lemma-0904-1}, the matrix $A$ in Lemma~\ref{N_version_lemma_2} includes additional terms $f_1,\ldots,f_l$. This results in the potential occurrence of the case described in Lemma~\ref{N_version_lemma_1} during the process of reducing $A$ to its Smith normal form; thus, we assume that $J_i(A) = K[x,y]$ holds for all $i=1,\ldots,l$.
\end{remark}

\begin{proof} If $r=0$, then $A=\varphi^{t'+1}\diag\{f_1,\ldots,f_l\}U$. Assume $r>0$.
 Set $A_{01} = \diag\{f_1,\ldots,f_l\}$ and $A_{02} = \diag\{\varphi^{t_1},\ldots,\varphi^{t_r},\varphi^{t'},\ldots,\varphi^{t'}\}\cdot U \cdot \diag\{1,\ldots,1, \varphi,\ldots,\varphi\}$. Then $A = A_{01}A_{02}$. Since $\gcd(\det(A_{01}),\det(A_{02}))=1$, Lemma~\ref{Lu24_lemma-On} gives $d_i(A) = d_i(A_{01})d_i(A_{02})$ for $i=1,\ldots,r$. Since $d_i(A) = f_1\cdots f_i \varphi^{t_1+\cdots+t_i}$ for $i=1,\ldots,r$, we have $d_i(A_{02}) = \varphi^{t_1+\cdots+t_i}$, where $i=1,\ldots,r$. Moreover, it follows from $J_i(A)=K[x,y]$ that $J_i(A_{02})= K[x,y]$, where $i=1,\ldots,r$. By Lemma~\ref{lemma-0904-1}, we deduce that the Smith normal form of $A_{02}$ is $\diag\{\varphi^{t_1},\ldots,\varphi^{t_r},\varphi^{t'+1},
 \ldots,\varphi^{t'+1}\}$. Using Lemma~\ref{Lu24_lemma-On} again, we conclude that the Smith normal form of $A$ is
 \[S_A = \diag\{f_1\varphi^{t_1},\ldots,f_r\varphi^{t_r},
 f_{r+1}\varphi^{t'+1},\ldots,f_l\varphi^{t'+1}\}.\]
 In the following, we prove that $A\sim S_A$.

 If $t_1=\cdots=t_r = t'$, then
 \[ A = \varphi^{t_1} \cdot \diag\{f_1,\ldots,f_r,f_{r+1},\ldots,f_l\}\cdot U \cdot \diag\{1,\ldots,1,\underbrace{\varphi,\ldots,\varphi}_{l-r}\}.\]
 Let $B = \diag\{f_1,\ldots,f_r,f_{r+1},\ldots,f_l\}\cdot U \cdot \diag\{1,\ldots,1,\underbrace{\varphi,\ldots,\varphi}_{l-r}\}$. Then by Lemma~\ref{lem-Lu25-04-1}, the Smith normal form of $B$ is $S_B = \diag\{f_1,\ldots,f_r,f_{r+1}\varphi,\ldots,f_l\varphi\}$. Since $A = \varphi^{t_1} B$, it is easy to check that $J_i(B) = K[x,y]$ for $i=1,\ldots,l$. Lemma~\ref{N_version_lemma_1} implies that $B\sim S_B$. Hence, we have $A\sim S_A$.

 If $t_r < t'$, then by the same method proposed in the Second part of Lemma~\ref{lemma-0904-1}, there exists a unimodular matrix $V\in K[x,y]^{l\times l}$ such that
 \[ AV = \begin{pmatrix}\begin{smallmatrix}
	f_1 \varphi^{t_1} & &  &  &  &  \\
	& \ddots & & & & \\
	&        & & & & \\
	&  & f_r \varphi^{t_r} & &  &  \\
	f_{r+1}\varphi^{t'}v_{r+1,1} & \cdots & f_{r+1}\varphi^{t'}v_{r+1,r}
    & f_{r+1}\varphi^{t'}v_{r+1,r+1} & \cdots & f_{r+1}\varphi^{t'}v_{r+1,l} \\
	\vdots & \ddots & \vdots & \vdots & \ddots & \vdots \\
	&  & & & & \\
	f_{l}\varphi^{t'}v_{l,1} & \cdots & f_{l}\varphi^{t'}v_{l,r} &
    f_{l}\varphi^{t'}v_{l,r+1} & \cdots &
    f_{l}\varphi^{t'}v_{l,l}\end{smallmatrix}\end{pmatrix},\]
 where $v_{ij}\in K[x,y]$ with $r+1 \leq i \leq l$ and $1 \leq j \leq l$. Since $f_1\mid \cdots \mid f_l$ and $t_1\leq \cdots \leq t_r < t'$, we have
 \[ A \sim \begin{pmatrix}\begin{smallmatrix}
	f_1 \varphi^{t_1} & &  &  &  &  \\
	& \ddots & & & & \\
	&        & & & & \\
	&  & f_r \varphi^{t_r} & &  &  \\
	&   &  & f_{r+1}\varphi^{t'}v_{r+1,r+1} & \cdots &
      f_{r+1}\varphi^{t'}v_{r+1,l} \\
	 &  &  & \vdots & \ddots & \vdots \\
	&  & & & & \\
    &   &  & f_{l}\varphi^{t'}v_{l,r+1} & \cdots &
    f_{l}\varphi^{t'}v_{l,l}\end{smallmatrix}\end{pmatrix}.\]
 Let $C = \begin{pmatrix} \frac{f_{r+1}}{f_r}v_{r+1,r+1} & \cdots & \frac{f_{r+1}}{f_r} v_{r+1,l} \\ \vdots & \ddots & \vdots \\ \frac{f_{l}}{f_r}v_{l,r+1} & \cdots & \frac{f_{l}}{f_r}v_{l,l}\end{pmatrix}$, where $C\in K[x,y]^{(l-r)\times (l-r)}$. Then
 \[A\sim \diag\{f_1\varphi^{t_1},\ldots,f_r\varphi^{t_r},f_{r}\varphi^{t'},
 \ldots,f_r\varphi^{t'}\}\cdot \begin{pmatrix} \mathbf{I}_r &  \\ & C\end{pmatrix}.\]
 Based on Lemma~\ref{lemma-Lu2025-01}, we have
 \[d_i(C) = \frac{f_{r+1}\cdots f_{r+i}}{f_r^i}\varphi^i ~\text{ and }~ J_i(C) = K[x,y],\]
 where $i=1,\ldots,l-r$. It follows from $\varphi\mid d_1(C)$ that there exists $C_1\in K[x,y]^{(l-r)\times (l-r)}$ such that $C = \varphi \cdot C_1$, where $C_1$ satisfies $d_i(C_1) = \frac{f_{r+1}\cdots f_{r+i}}{f_r^i}$ and $J_i(C_1) = K[x,y]$ for $i=1,\ldots,l-r$. Using Lemma~\ref{lem-Lu25LAA-3}, we derive that
 \[C_1\sim \diag\{\frac{f_{r+1}}{f_r},\ldots,\frac{f_l}{f_r}\}.\]
 Therefore, it can be concluded that
 \[A\sim \diag\{f_1\varphi^{t_1},\ldots,f_r\varphi^{t_r},
 f_{r+1}\varphi^{t'+1},\ldots,f_l\varphi^{t'+1}\}=S_A.\]

 If there exists an integer $\kappa$ with $1 \leq \kappa \leq r-1$ such that $t_1\leq \cdots \leq t_\kappa < t_{\kappa+1} = \cdots = t_r = t'$, then we can use the same method to prove that
 \[A\sim \diag\{f_1\varphi^{t_1},\ldots,f_\kappa\varphi^{t_\kappa},f_{\kappa}\varphi^{t_{\kappa+1}},
 \ldots,f_\kappa\varphi^{t_{\kappa+1}}\}\cdot \begin{pmatrix} \mathbf{I}_\kappa &  \\ & D\end{pmatrix},\]
 where $D\in K[x,y]^{(l-\kappa)\times (l-\kappa)}$. Applying Lemma~\ref{lemma-Lu2025-01} again, we get
 \[d_i(D) = \left\{\begin{array}{ll}
	\frac{f_{\kappa+1}\cdots f_{\kappa+i}}{f_\kappa^i}, &
         1 \leq i \leq r-\kappa;\\
	\frac{f_{\kappa+1}\cdots f_{\kappa+i}}{f_\kappa^i}\varphi^{i-(r-\kappa)}
          , & r-\kappa+1 \leq i \leq l-\kappa.
  \end{array}\right.\]
 Moreover, $J_i(D) = K[x,y]$ for $i=1,\ldots,l-\kappa$. It follows from $\varphi \nmid d_{r - \kappa}(D)$ and $\varphi\mid d_{r - \kappa +1}(D)$ that $\rank(\psi_{pq}(D)) = r - \kappa$. Since $\det(D) \doteq \frac{f_{\kappa+1}\cdots f_{l}}{f_\kappa^{l-\kappa}}\varphi^{l-r}$, Lemma~\ref{N_version_lemma_1} gives
 \[D\sim \diag\{\frac{f_{\kappa+1}}{f_\kappa},\ldots,\frac{f_r}{f_\kappa},
 \frac{f_{r+1}}{f_\kappa}\varphi,\ldots,\frac{f_l}{f_\kappa}\varphi\}.\]
 This implies that
 \[A\sim \diag\{f_1\varphi^{t_1},\ldots,f_\kappa\varphi^{t_\kappa},f_{\kappa+1}\varphi^{t_{\kappa+1}},
 \ldots,f_r\varphi^{t_{r}},f_{r+1}\varphi^{t'+1},\ldots,f_l\varphi^{t'+1}\}=S_A.\]
\end{proof}

\begin{theorem}\label{N_version_theorem_1}
 Let $F\in K[x,y]^{l\times l}$ with $\det(F) = f\varphi^t$, where $f\in K[x]\setminus \{0\}$ and $t$ is a positive integer. Then $F$ is equivalent to its Smith normal form if and only if $J_i(F) = K[x,y]$ for $i=1,\ldots,l$.
\end{theorem}

\begin{proof}
 Without loss of generality, assume that the Smith normal form of $F$ is
 \[S_F = \diag\{f_1\varphi^{t_1},\ldots,f_l\varphi^{t_l}\},\]
 where $f_1,\ldots,f_l\in K[x]$ satisfy $f_1\mid \cdots \mid f_l$ and $f \doteq \prod_{i=1}^{l}f_i$; $t_1,\ldots,t_l$ are integers that satisfy $0\leq t_1\leq \cdots \leq t_l$ and $t = \sum_{i=1}^{l}t_i$.

 \emph{Necessity}. It is easy to see that $J_i(S_F) = K[x,y]$, where $i=1,\ldots,l$. Since $F\sim S_F$, Lemma~\ref{lem-invariant} shows $J_i(F) = K[x,y]$ for $i=1,\ldots,l$.

 \emph{Sufficiency}. The case $l=1$ is immediate. Assume $l\geq2$. According to Theorem~\ref{PFT}, there exist $F_1,F_2\in K[x,y]^{l\times l}$ such that $F=F_1F_2$ with $\det(F_1) = f$ and $\det(F_2) = \varphi^t$. This gives $\gcd(\det(F_1),\det(F_2))=1$. By Lemma~\ref{Lu24_lemma-On}, we have $d_i(F) = d_i(F_1)\cdot d_i(F_2)$ and $J_i(F_1)=J_i(F_2) = K[x,y]$, where $i=1,\ldots,l$. It follows that the Smith normal forms of $F_1$ and $F_2$ are $S_{F_1} = \diag\{f_1,\ldots,f_l\}$ and $S_{F_2} = \diag\{\varphi^{t_1},\ldots,\varphi^{t_l}\}$, respectively. Based on Lemma~\ref{lem-Lu25LAA-3}, we get $F_1\sim S_{F_1}$. Hence, there exists a unimodular matrix $V_1\in K[x,y]^{l\times l}$ such that $F\sim S_{F_1} \cdot V_1 \cdot F_2$. Let $V_1 \cdot F_2 = \varphi^{t_1} F_3$. Then $J_i(F_3) = K[x,y]$ for $i=1,\ldots,l$, and the Smith normal form of $F_3$ is $S_{F_3} = \diag\{1,\varphi^{t_2-t_1},\ldots,\varphi^{t_l-t_1}\}$. It is obvious that
 \[F\sim \diag\{f_1\varphi^{t_1},f_2\varphi^{t_1},\ldots,f_l\varphi^{t_1}\} \cdot F_3.\]
 If $t_2=t_1$, then
 \[F\sim \diag\{f_1\varphi^{t_1},f_2\varphi^{t_2},\ldots,f_l\varphi^{t_2}\} \cdot F_3.\]
 If $t_2>t_1$, then Lemma~\ref{lemma-Lu25Theory-3} implies $\rank(\psi_{pq}(F_3)) = 1$. Using Lemma~\ref{lemma-Lu25Theory-1}, there exists a unimodular matrix $U_1\in K[x]^{l\times l}$ such that $F_3 = U_1\cdot \diag\{1, \varphi,\ldots,\varphi\}\cdot F_4$, where $F_4\in K[x,y]^{l\times l}$. By Lemma~\ref{lemma-0904-2}, the Smith normal form of $F_4$ is
 \[S_{F_4} = \diag\{1,\varphi^{t_2-t_1-1},\ldots,\varphi^{t_l-t_1-1}\}.\]
 It follows that
 \[F\sim \diag\{f_1\varphi^{t_1},f_2\varphi^{t_1},\ldots,f_l\varphi^{t_1}\} \cdot U_1\cdot \diag\{1, \varphi,\ldots,\varphi\}\cdot F_4.\]
 Let $A = \diag\{f_1\varphi^{t_1},f_2\varphi^{t_1},\ldots,f_l\varphi^{t_1}\} \cdot U_1\cdot \diag\{1, \varphi,\ldots,\varphi\}$. Applying Lemma~\ref{lem-Lu25-04-1} to $\varphi^{-t_1}A$, whose left diagonal factor has entries $f_i\in K[x]$, shows that the Smith normal form of $A$ is
 \[S_A = \diag\{f_1\varphi^{t_1},f_2\varphi^{t_1+1},\ldots,f_l\varphi^{t_1+1}\}.\]
 Hence, we deduce that $d_i(F) = d_i(A)\cdot d_i(F_4)$ and $J_i(A) = J_i(F_4) = K[x,y]$, where $i=1,\ldots,l$. Indeed, cancelling $d_i(F)$ in $I_i(F)\subseteq I_i(A)I_i(F_4)$ gives $J_i(F)\subseteq J_i(A)J_i(F_4)$. Lemma~\ref{N_version_lemma_2} gives $A\sim S_A$. Then there exists a unimodular matrix $V_2\in K[x,y]^{l\times l}$ such that
 \[F\sim \diag\{f_1\varphi^{t_1},f_2\varphi^{t_1+1},\ldots,f_l\varphi^{t_1+1}\} \cdot V_2 \cdot F_4.\]
 Let $F_5 = V_2 \cdot F_4$. Then the Smith normal form $S_{F_5}$ of $F_5$ satisfies $S_{F_5} = S_{F_4}$. In addition, $J_i(F_5) = K[x,y]$ for $i=1,\ldots,l$. If $t_2 = t_1+1$, then
 \[F\sim \diag\{f_1\varphi^{t_1},f_2\varphi^{t_2},\ldots,f_l\varphi^{t_2}\} \cdot F_5.\]
 If $t_2>t_1+1$, then using Lemma~\ref{lemma-Lu25Theory-3} again we have $\rank(\psi_{pq}(F_5)) = 1$. Applying the above method, there exists $F_6\in K[x,y]^{l\times l}$ such that
 \[F\sim \diag\{f_1\varphi^{t_1},f_2\varphi^{t_1+2},\ldots,f_l\varphi^{t_1+2}\} \cdot F_6,\]
 where the Smith normal form of $F_6$ is $S_{F_6} = \diag\{1,\varphi^{t_2-t_1-2},\ldots,\varphi^{t_l-t_1-2}\}$, and $J_i(F_6) = K[x,y]$ for $i=1,\ldots,l$.

 At each step $t_1\leq t'<t_l$, Lemmas~\ref{lemma-Lu25Theory-3} and~\ref{lemma-Lu25Theory-1} give $F\sim AG$, where $A$ has the form in Lemma~\ref{N_version_lemma_2} with $r=\#\{j:t_j\leq t'\}$. Let $D$ be the product of the two diagonal factors of $A$. Since Lemma~\ref{lemma-0904-2} reduces each positive exponent of $\varphi$ by one, the Cauchy--Binet formula gives
 \[ d_i(F)=d_i(D)d_i(G)\mid d_i(A)d_i(G)\mid d_i(F). \]
 Thus $d_i(A)=d_i(D)$ and, as above, $J_i(A)=J_i(G)=K[x,y]$ for all $i$, so Lemma~\ref{N_version_lemma_2} gives $A\sim D$. Repeating the above calculation process, we obtain the following equivalence relation within a finite number of steps:
 \[F\sim \diag\{f_1\varphi^{t_1},f_2\varphi^{t_2},\ldots,f_l\varphi^{t_l}\}.\]
\end{proof}

\begin{corollary}\label{N_version_corollary_1}
 Let $F\in K[x,y]^{l\times m}$ satisfy $\rank(F) = r$ and $d_r(F) = f\varphi^t$, where $f\in K[x]$, $r$ is an integer with $1\leq r \leq \min\{l,m\}$, and $t$ is a positive integer. Then $F$ is equivalent to its Smith normal form if and only if $J_i(F) = K[x,y]$ for $i=1,\ldots,r$.
\end{corollary}

\begin{proof}
 The necessity is obvious from Lemma~\ref{lem-invariant}. It suffices to prove the sufficiency.

 Since $J_r(F)=K[x,y]$, Lemma~\ref{Lin-Bose Con} shows that there are $G_1\in K[x,y]^{l\times r}$ and $F_1\in K[x,y]^{r\times m}$ such that $F = G_1F_1$ with $F_1$ being a ZLP matrix. Using the Quillen--Suslin Theorem, there exists a unimodular matrix $V\in K[x,y]^{m\times m}$ such that $F_1V = (\mathbf{I}_r,0_{r\times (m-r)})$. Combining the above two equations, we have $FV = (G_1,0_{l\times (m-r)})$. Since $V$ is unimodular, Lemma~\ref{lem-invariant} gives $J_r(G_1) = J_r(F) = K[x,y]$. Applying Lemma~\ref{Lin-Bose Con} to $G_1^{\mathsf T}$ and transposing, we obtain $G_2\in K[x,y]^{l\times r}$ and $G_3\in K[x,y]^{r\times r}$ such that $G_1 = G_2G_3$ and $G_2$ is a ZRP matrix. Based on the Quillen--Suslin Theorem applied to $G_2^{\mathsf T}$, there is a unimodular matrix $U\in K[x,y]^{l\times l}$ such that $UG_2 = \begin{pmatrix} \mathbf{I}_r \\ 0_{(l-r)\times r}\end{pmatrix}$. This yields
 \[UFV = \begin{pmatrix}
         G_3 & 0_{r\times (m-r)} \\
         0_{(l-r)\times r} & 0_{(l-r)\times (m-r)}
         \end{pmatrix}.\]
 Hence, we deduce that $d_i(G_3) = d_i(F)$ and $J_i(G_3) = J_i(F)$, where $i=1,\ldots,r$. According to Theorem~\ref{N_version_theorem_1}, we obtain $G_3\sim \diag\{\omega_1,\ldots, \omega_r\}$, where $\omega_i = \frac{d_i(G_3)}{d_{i-1}(G_3)}=\frac{d_i(F)}{d_{i-1}(F)}$ for $i=1,\ldots,r$. Therefore, it can be concluded that $F$ is equivalent to its Smith normal form.
\end{proof}

Combining Lemma~\ref{lem-Lu25LAA-3} and Corollary~\ref{N_version_corollary_1}, we can easily deduce the following conclusion.

\begin{corollary}\label{N_version_corollary_2}
 Let $F\in K[x,y]^{l\times m}$ satisfy $\rank(F) = r$ and $d_r(F) = f_1(f_2y-f_3)^t$, where $f_1,f_2,f_3\in K[x]$, $r$ is an integer with $1\leq r \leq \min\{l,m\}$, and $t$ is a nonnegative integer. Then $F$ is equivalent to its Smith normal form if and only if $J_i(F) = K[x,y]$ for $i=1,\ldots,r$.
\end{corollary}

 Since $\rank(F) = r$ with $1\leq r \leq \min\{l,m\}$ in Corollary~\ref{N_version_corollary_2}, we have $d_r(F) \neq 0$. If $f_2 = 0$ or $t=0$, then $d_r(F)\in K[x] \setminus \{0\}$. In this case apply Lemma~\ref{lem-Lu25LAA-3} after the reduction to a square matrix in the proof of Corollary~\ref{N_version_corollary_1}. Otherwise, let $g = \gcd(f_2,f_3)$ and set $f_2 = gp$ and $f_3 = gq$. In this case, we obtain $d_r(F) = (f_1g^t)(py-q)^t$, where $f_1g^t\in K[x] \setminus \{0\}$ and $\gcd(p,q)=1$. Now apply Corollary~\ref{N_version_corollary_1} with $\varphi=(py-q)/c$ and $f=f_1(cg)^t$, where $c$ is the leading coefficient of $py-q$.

 \begin{remark}
  Assume that computations over $K$ and unimodular completion are effective. First, the Gr\"{o}bner basis algorithm in~\cite{Buchberger1985G} can be used to determine whether $J_i(F)$ equals the unit ideal $K[x,y]$. Second, Guiver and Bose~\cite{Guiver1982Poly} devised a constructive algorithm for the Primitive Factorization Theorem. Third, any matrix over $K[x]$ can be reduced to its Smith normal form by means of elementary row and column operations (see the proof of Theorem~S1.1 on Page~317 of~\cite{Gohberg1982Matrix}). If $F$ in Corollary~\ref{N_version_corollary_2} satisfies $J_i(F)=K[x,y]$ for $1\leq i\leq r$, an algorithm can be designed to construct two unimodular matrices $U$ and $V$ that reduce $F$ to its Smith normal form.
 \end{remark}

\section{Illustrative Example}\label{Sec_example}

 In this section, we use an example to illustrate the effectiveness of Theorem~\ref{N_version_theorem_1}.

 \begin{example}\label{Main_Example}
  Let $F \in \mathbb{Q}[x,y]^{3\times 3}$, where
 \[\left\{\begin{array}{ll}
	F[1,1] & = -x^3y+x^2y+x^2-x, \\
	F[1,2] & = 0, \\
    F[1,3] & = -x^3y^2+x^2y^2+2x^2y-2xy-x+1, \\
    F[2,1] & = x^5y-x^4y-x^4+2x^3y+x^3-x^2+2x+1, \\
    F[2,2] & = x^2-x+y-1, \\
    F[2,3] & = x^5y^2-x^4y^2-2x^4y+2x^3y^2+2x^3y+x^3-3x^2y-x^2+xy+x-1,\\
    F[3,1] & = x^6y-2x^5y-x^5+2x^4y+2x^4-x^3+x^2, \\
    F[3,2] & = x^3-2x^2+x, \\
    F[3,3] & = x^6y^2-2x^5y^2-2x^5y+2x^4y^2+4x^4y+x^4-3x^3y-2x^3+x^2,
 \end{array}\right.\]
 $F[i,j]$ denotes the $(i,j)$-th entry of $F$ for $1\leq i,j\leq 3$, and $\mathbb{Q}$ is the field of rational numbers.

 By calculation, we have $d_1(F) =1$, $d_2(F) = xy-1$ and $d_3(F) = x(x-1)(xy-1)^3$. It follows that the Smith normal form of $F$ is
 \[S_F = \begin{pmatrix}
           1 &      &   \\
             & xy-1 &   \\
             &      & x(x-1)(xy-1)^2
         \end{pmatrix}.\]
 In addition, $J_i(F) = \mathbb{Q}[x,y]$ for $i=1,2,3$. Theorem~\ref{N_version_theorem_1} gives that $F\sim S_F$. Next, we will demonstrate via specific calculations how to construct two unimodular matrices $U,V \in \mathbb{Q}[x,y]^{3\times 3}$ that reduce $F$ to $S_F$, i.e., $UFV=S_F$.

 Using the Primitive Factorization Theorem, there exist $F_1,F_2\in \mathbb{Q}[x,y]^{3\times 3}$ such that
 \[ F = F_1F_2 \text{ with } \det(F_1) = x(x-1).\]
 By calculation, we obtain $F_1 = \diag\{x-1,1,x\}$. It is easy to check that the Smith normal form of $F_1$ is $S_1 = \diag\{1,1,x(x-1)\}$. Since $F_1\in \mathbb{Q}[x]^{3\times 3}$, there exist two unimodular matrices
 \[ U_1 = \begin{pmatrix}
            0 & 1 & 0 \\
            -1 & 0 & 1 \\
            x & 0 & 1-x
          \end{pmatrix} \text{ and } ~
    V_1 = \begin{pmatrix}
            0 & 1 & x \\
            1 & 0 & 0 \\
            0 & 1 & x-1
          \end{pmatrix}\]
 such that $U_1F_1V_1 = S_1$. Thus, $F = U_1^{-1}S_1V_1^{-1}F_2$. Let $F_3 = V_1^{-1}F_2$. Then $\det(F_3) = (xy-1)^3$. Lemma~\ref{Lu24_lemma-On} shows that $d_2(F_3) = xy-1$. Based on Lemma~\ref{lemma-Lu25Theory-1}, there exists a unimodular matrix $U_2\in \mathbb{Q}[x]^{3\times 3}$ such that
 \[F_3 = U_2\cdot \diag\{1,xy-1,xy-1\}\cdot F_4,\]
 where $F_4\in \mathbb{Q}[x,y]^{3\times 3}$. In the following, we construct the matrix $U_2$ such that the above equation holds.

 By replacing the variable $y$ in the matrix $F_3$ with $\frac{1}{x}$, we get
 \[F_3(x,\frac{1}{x}) = \begin{pmatrix}
                         (x+1)^2 & \frac{1}{x}(x+1)(x-1)^2 & 0 \\
                         x^2(x+1) & x(x-1)^2 & 0 \\
                         -x(x+1) & -(x-1)^2 & 0
                       \end{pmatrix}.\]
 Let $F_{31} = x\cdot F_3(x,\frac{1}{x})$. Then there exists a unimodular matrix
 \[V_2 = \begin{pmatrix}
         1 & 0 & 1 \\
         0 & 1 & x \\
         x & 0 & x+1
         \end{pmatrix}\]
 such that
 \[ V_2F_{31} = \begin{pmatrix}
             x(x+1) & (x-1)^2 & 0 \\
             0 & 0 & 0 \\
             0 & 0 & 0
             \end{pmatrix}.\]
 Set $F_{32} = V_2 F_3$. It follows that
 \[\psi_{pq}(F_{32}) = V_2 \cdot F_3(x,\frac{1}{x}) = \begin{pmatrix}
             (x+1) & \frac{1}{x}(x-1)^2 & 0 \\
             0 & 0 & 0 \\
             0 & 0 & 0
             \end{pmatrix},\]
 where $p=x$ and $q=1$. Lemma~\ref{lem-Lu25LAA} implies that $F_{32} = \diag\{1,xy-1,xy-1\}\cdot F_4$, where $F_4\in \mathbb{Q}[x,y]^{3\times 3}$. Let $U_2 = V_2^{-1}$. Hence, we obtain
 \[U_2 = \begin{pmatrix}
           x+1 & 0 & -1 \\
           x^2 & 1 & -x \\
           -x & 0 & 1
         \end{pmatrix}\]
 and
 \[F_4 = \begin{pmatrix}
           (x+1)(x^3y-x^2y-x^2+x+1) & x+y-2 & (xy-1)(x^3y-x^2-xy+2) \\
           -x & 0 & -(xy-1) \\
           x(2x^2-3x-1) & 1 & (xy-1)(2x^2-3x-1)
         \end{pmatrix}\]
 such that
 \[F_3 = U_2 \cdot \diag\{1,xy-1,xy-1\}\cdot F_4,\]
 where $\det(F_4) = xy-1$. Set $S_2 = \diag\{1,xy-1,xy-1\}$. Now, we have
 \[F = U_1^{-1}S_1U_2S_2F_4.\]
 Let $D = S_1U_2S_2$. Lemma~\ref{lem-Lu25-04-1} gives that the Smith normal form of $D$ is \[S_D = \diag\{1,xy-1,x(x-1)(xy-1)\}.\]
 Then, $d_1(D) =1$, $d_2(D) = xy-1$ and $d_3(D) = x(x-1)(xy-1)^2$. It is easy to verify that $d_i(F) = d_i(D)\cdot d_i(F_4)$ for $i=1,2,3$. It follows from the Cauchy--Binet formula that $J_i(D) = \mathbb{Q}[x,y]$ for $i=1,2,3$. Applying Lemma~\ref{N_version_lemma_1}, we have $D\sim S_D$. Since
 \[D = \begin{pmatrix}
         x+1 & 0 & 1-xy \\
         x^2 & xy-1 & -x(xy-1) \\
         -x^2(x-1) & 0 & x(x-1)(xy-1)
       \end{pmatrix},\]
 the entries in the first column of $D$ have no common zeros. Let
 \[U_3 = \begin{pmatrix}
           1-x & 1 & 0 \\
           -x^2 & x+1 & 0 \\
           0 & x-1 & 1
         \end{pmatrix} \text{ and } ~
   U_4 = \begin{pmatrix}
           1 & 1-xy & xy-1 \\
           0 & 1 & 0 \\
           0 & 0 & 1
         \end{pmatrix}.\]
 Then $U_3,U_4$ are two unimodular matrices. Moreover, we have
 \[U_3DU_4 = \begin{pmatrix}
               1 & 0 & 0 \\
               0 & (x+1)(xy-1) & -x(xy-1) \\
               0 & (x-1)(xy-1) & 0
             \end{pmatrix}.\]
 Set $D_1 = \begin{pmatrix} 1 & 0 & 0 \\ 0 & x+1 & -x \\ 0 & x-1 & 0\end{pmatrix}$. Then, $U_3DU_4 = S_2D_1$. Since $D_1\in \mathbb{Q}[x]^{3\times 3}$, there exist two unimodular matrices
 \[V_3 = \begin{pmatrix}
           1 & 0 & 0 \\
           0 & 1 & 0 \\
           0 & 1-x & 1
         \end{pmatrix} \text{ and } ~
  V_4 = \begin{pmatrix}
          1 & 0 & 0 \\
          0 & 1 & x \\
          0 & 1 & x+1
        \end{pmatrix}\]
 such that $V_3D_1V_4 = \diag\{1,1,x(x-1)\} = S_1$. It is easy to see that $S_2V_3^{-1} = V_3^{-1}S_2$ and $S_D = S_2S_1$. Therefore, we have
 \[ D = U_3^{-1}V_3^{-1}S_DV_4^{-1}U_4^{-1}.\]
 It follows that
 \[F = U_1^{-1}U_3^{-1}V_3^{-1}S_DV_4^{-1}U_4^{-1}F_4.\]
 Let $F_5 = V_4^{-1}U_4^{-1}F_4$. Then $\det(F_5) = xy-1$. Applying Lemma~\ref{lemma-Lu25Theory-1} again, there exists a unimodular matrix
 \[U_5 = \begin{pmatrix}
           x+1 & -x^2+2x-1 & -1 \\
           -2x^4+3x^3-x & 2x^5-7x^4+8x^3-2x^2-3x+1 & 2x^3-3x^2+1 \\
           2x^3-3x^2 &  -2x^4+7x^3-8x^2+3x+1 & -2x^2+3x
         \end{pmatrix}\]
 such that $F_5 = U_5\cdot \diag\{1,1,xy-1\}\cdot F_6$, where
 \[F_6 = \begin{pmatrix}
          f_{11}  & -xy+x+y-1 & -(x^2-3x+1)(xy-1)^2 \\
           0 & 1 & 0 \\
           -x^4+3x^3-x^2 & -x+1 & f_{33}
         \end{pmatrix},\]
 where $f_{11} = -x^4y+3x^3y+x^3-x^2y-3x^2+x+1$ and $f_{33} = -x^4y+3x^3y+x^3-x^2y-3x^2+x-1$. Let $S_3 = \diag\{1,1,xy-1\}$. Then we get
 \[F = (U_1^{-1}U_3^{-1}V_3^{-1})S_DU_5S_3F_6.\]
 Let $D_2 = S_DU_5S_3$. Then the Smith normal form of $D_2$ is $S_F$. Clearly, $J_i(D_2) = \mathbb{Q}[x,y]$ for $i=1,2,3$. This implies that $D_2\sim S_F$. Since $(x+1, -x^2+2x-1, -xy+1)$ is the first row of $D_2$, it is easy to check that it is a ZLP matrix. According to the Quillen--Suslin Theorem, there exists a unimodular matrix
 \[ U_6 = \begin{pmatrix}
            -\frac{1}{4}x+\frac{3}{4} & xy+x+y-3 & x^2-2x+1 \\
            -\frac{1}{4} & y+1 & x+1 \\
            0 & 4 & 0
          \end{pmatrix}\]
 such that
 \[D_2 \cdot U_6 = \begin{pmatrix}
                     1 & 0 & 0 \\
                     h_{11} & h_{12} & h_{13} \\
                     h_{21} & h_{22} & h_{23}
                   \end{pmatrix},\]
 where
 \[\left\{\begin{array}{ll}
	h_{11} & = -\frac{1}{4}(2x^4-x^3-3x^2+1)(xy-1), \\
	h_{12} & = (2x^4y+2x^4-x^3y-9x^3-3x^2y+9x^2+y-3)(xy-1), \\
    h_{13} & = (2x^5-7x^4+8x^3-3x^2-3x+1)(xy-1), \\
    h_{21} & = \frac{1}{4}x(x-1)(x^2-x-1)(2x+1)(xy-1), \\
    h_{22} & = -x(x-1)(2x^3y+2x^3-x^2y-9x^2-3xy+9x-y-1)(xy-1), \\
    h_{23} & = -x(x-1)(2x^4-7x^3+8x^2-4x-1)(xy-1).
 \end{array}\right.\]
 Let
 \[U_7 = \begin{pmatrix}
           1 & 0 & 0 \\
           -h_{11} & 1 & 0\\
           -h_{21} & 0 & 1
         \end{pmatrix}.\]
 Then $U_7$ is a unimodular matrix. Let $D_3 = U_7 \cdot D_2 \cdot U_6$. Then
 \[D_3 = \begin{pmatrix}
                     1 & 0 & 0 \\
                     0 & h_{12} & h_{13} \\
                     0 & h_{22} & h_{23}
                   \end{pmatrix}.\]
 It is easy to see that $(xy-1)\mid h_{1j}$ and $x(x-1)(xy-1)\mid h_{2j}$ for $j=2,3$. This gives that
 \[ D_3 = S_D \cdot \begin{pmatrix}
                     1 & 0 & 0 \\
                     0 & h_{12}' & h_{13}' \\
                     0 & h_{22}' & h_{23}'
                   \end{pmatrix},\]
 where $h_{12}' = \frac{1}{xy-1}\cdot h_{12}$, $h_{13}' = \frac{1}{xy-1}\cdot h_{13}$, $h_{22}' = \frac{1}{x(x-1)(xy-1)}\cdot h_{22}$ and $h_{23}' = \frac{1}{x(x-1)(xy-1)}\cdot h_{23}$. Set $D_4 = \begin{pmatrix} 1 & 0 & 0 \\ 0 & h_{12}' & h_{13}' \\ 0 & h_{22}' & h_{23}'\end{pmatrix}$. Then $\det(D_4) = 4(xy-1)$. Using Lemma~\ref{lemma-Lu25Theory-1} again, there exists a unimodular matrix
 \[U_8 = \begin{pmatrix}
           1 & 0 & 0 \\
           0 & 2x^5-7x^4+8x^3-3x^2-3x+1 & 2x^4-9x^3+9x^2-3 \\
           0 & -2x^4+7x^3-8x^2+4x+1 & -2x^3+9x^2-9x+1
         \end{pmatrix}\]
 such that
 \[ D_4 = U_8 \cdot S_3 \cdot D_5,\]
 where
 \[ D_5 = \begin{pmatrix}
            1 & 0 & 0 \\
            0 & y & 1 \\
            0 & -1 & 0
          \end{pmatrix}.\]
 Obviously, $D_5$ is a unimodular matrix. Now, we get
 \[D_2 = U_7^{-1}S_2(S_1U_8S_3)D_5U_6^{-1}.\]
 Let $D_6 = S_1U_8S_3$. Then we can use the above method to obtain two matrices $V_5,V_6\in \mathbb{Q}[x,y]^{3\times 3}$ such that
 \[V_5D_6V_6 = S_1S_3,\]
 where
 \[V_5 = \begin{pmatrix}
           1 & 0 & 0 \\
           0 & \frac{7}{4}x^5-\frac{61}{8}x^4+\frac{47}{4}x^3-\frac{29}{4}x^2
           -\frac{1}{8}x+1 & \frac{7}{4}x^4-\frac{47}{8}x^3+
           \frac{47}{8}x^2-\frac{1}{2}x-\frac{25}{8} \\
           0 & \frac{1}{2}x^6-\frac{9}{4}x^5+\frac{15}{4}x^4-3x^3+\frac{3}{4}x^2
           +\frac{1}{4}x & \frac{1}{2}x^5-\frac{7}{4}x^4
           +2x^3-\frac{3}{4}x^2-\frac{3}{4}x+\frac{1}{4}
         \end{pmatrix}\]
 and
 \[V_6 = \begin{pmatrix}
           1 & 0 & 0 \\
           0 & 1 & -\frac{7}{2}x^2y+3xy+\frac{7}{2}x-3 \\
           0 & 0 & 1
         \end{pmatrix}.\]
 Since $S_2V_5^{-1} = V_5^{-1}S_2$, we get
 \[D_2 = (U_7^{-1}V_5^{-1})\cdot S_F \cdot (V_6^{-1}D_5U_6^{-1}).\]
 Combining the above equations, we obtain
 \[F = (U_1^{-1}U_3^{-1}V_3^{-1}U_7^{-1}V_5^{-1}) \cdot S_F \cdot (V_6^{-1}D_5U_6^{-1}F_6).\]
 Set $U = V_5U_7V_3U_3U_1$ and $V = F_6^{-1}U_6D_5^{-1}V_6$. Then
 \[U = \begin{pmatrix}
         -1     & -x+1   & 1      \\
         u_{21} & u_{22} & u_{23} \\
         u_{31} & u_{32} & u_{33}
       \end{pmatrix} \text{ and }
   V = \begin{pmatrix}
         v_{11} & v_{12} & v_{13} \\
         -\frac{1}{4} & x+1 & v_{23} \\
         v_{31} & v_{32} & v_{33}
       \end{pmatrix}\]
 satisfy $UFV = S_F$, where
 \[\left\{\begin{array}{ll}
	u_{21} & = \frac{7}{4}x^4+\frac{7}{8}x^3y-5x^3-\frac{3}{4}x^2y
         +\frac{27}{8}x^2-\frac{1}{4}xy-\frac{1}{8}x-\frac{3}{4}, \\
	u_{22} & = \frac{7}{8}x^4y+\frac{7}{8}x^4-\frac{13}{8}x^3y
         -\frac{27}{8}x^3+\frac{1}{2}x^2y+\frac{15}{4}x^2+\frac{1}{4}xy
         -\frac{1}{2}x-\frac{1}{4}, \\
    u_{23} & = -\frac{7}{8}x^3y-\frac{7}{8}x^3+\frac{3}{4}x^2y
         +\frac{5}{2}x^2+\frac{1}{4}xy-\frac{3}{8}x-\frac{19}{8}, \\
    u_{31} & = \frac{1}{2}x^5+\frac{1}{4}x^4y-\frac{3}{2}x^4-\frac{1}{4}x^3y
         +\frac{5}{4}x^3-\frac{1}{2}x^2-\frac{1}{4}x, \\
    u_{32} & = \frac{1}{4}x^5y+\frac{1}{4}x^5-\frac{1}{2}x^4y
         -x^4+\frac{1}{4}x^3y+\frac{5}{4}x^3-\frac{1}{2}x^2, \\
    u_{33} & = -\frac{1}{4}x^4y-\frac{1}{4}x^4+\frac{1}{4}x^3y
         +\frac{3}{4}x^3-\frac{1}{4}x^2-\frac{1}{2}x+\frac{1}{4},\\
    v_{11} & = \frac{1}{4}x^4y-\frac{1}{2}x^3y-\frac{1}{4}x^3
         -\frac{1}{2}x^2y+\frac{1}{2}x^2+\frac{1}{2}x+\frac{1}{4}y+\frac{1}{4}, \\
    v_{12} & = -x^5y+5x^4y+x^4-8x^3y-5x^3+6x^2y+8x^2-xy-7x-y+3, \\
    v_{13} & = \frac{7}{2}x^7y^2-\frac{41}{2}x^6y^2-7x^6y+42x^5y^2+41x^5y
         +\frac{7}{2}x^5-39x^4y^2-  \\
           & ~~~~ 84x^4y -\frac{41}{2}x^4 +\frac{23}{2}x^3y^2+\frac{163}{2}x^3y
              +42x^3+\frac{9}{2}x^2y^2-33x^2y -\\
           & ~~~~ \frac{85}{2}x^2-4xy^2 -\frac{1}{2}xy+\frac{43}{2}x+4y-4, \\
    v_{23} & = -\frac{7}{2}x^3y-\frac{1}{2}x^2y+\frac{7}{2}x^2
         +4xy+\frac{1}{2}x-4,\\
    v_{31} & = -\frac{1}{4}x^4+\frac{1}{2}x^3+\frac{1}{2}x^2-\frac{1}{4}, \\
    v_{32} & = x^5-5x^4+8x^3-6x^2+x+1 , \\
    v_{33} & = -\frac{7}{2}x^7y+\frac{41}{2}x^6y+\frac{7}{2}x^6
         -42x^5y-\frac{41}{2}x^5+39x^4y +42x^4 - \\
           & ~~~~ \frac{23}{2}x^3y
         -39x^3-\frac{9}{2}x^2y+\frac{23}{2}x^2+4xy+\frac{9}{2}x.
 \end{array}\right.\]
 \end{example}

 Example~\ref{Main_Example} shows that constructing two unimodular matrices $U,V$ such that $UFV = S_F$ is not a trivial task.

\section{Concluding Remarks}\label{Sec_conclusion}

 This paper investigates the equivalence problem between a specific class of bivariate polynomial matrices and their Smith normal forms, and establishes that the necessary and sufficient condition for such matrices to be equivalent to their Smith normal forms is that the reduced minors of each order generate the unit ideal. Since bivariate polynomial rings lack favorable algorithms such as the Euclidean algorithm, all current progress has been achieved only for special cases. We hope that the results obtained in this paper can promote the development of this field.

\section*{Acknowledgments}
The authors would like to thank the editor and the anonymous referees for their valuable comments and constructive suggestions. This research was supported by the Sichuan Science and Technology Program under Grant No. 2024NSFSC0418, and the Fundamental Research Funds for the Central Universities under Grant No. 2682024ZTPY052.

\section*{Conflict of interest}
The authors declare that they have no conflict of interest.

\end{document}